\documentclass[12pt,oneside,english,reqno]{amsart}
\usepackage[T1]{fontenc}
\usepackage[latin9]{inputenc}
\usepackage{amsthm}

\makeatletter

\usepackage{mathtools}
\mathtoolsset{showonlyrefs}
\numberwithin{equation}{section}
\numberwithin{figure}{section}

\usepackage{geometry}
\usepackage[svgnames]{xcolor}
\usepackage[bookmarksnumbered=true]{hyperref} 
\hypersetup{
	colorlinks = true,
	linkcolor = Blue,
	anchorcolor = blue,
	citecolor = Green,
	filecolor = blue,
	urlcolor = FireBrick
}

\usepackage{tikz}
\usetikzlibrary{calc,arrows.meta}

\usepackage{aliascnt}
\usepackage[nameinlink]{cleveref}

\numberwithin{equation}{section}
\numberwithin{figure}{section}

\theoremstyle{plain}
\newtheorem{theorem}{Theorem}[section]

\theoremstyle{definition}
\newaliascnt{definition}{theorem}
\newtheorem{definition}[definition]{Definition}
\aliascntresetthe{definition}
\crefname{definition}{Definition}{Definitions}

\theoremstyle{definition}
\newaliascnt{question}{theorem}

\aliascntresetthe{question}
\crefname{question}{Question}{Questions}

\theoremstyle{definition}
\newaliascnt{remark}{theorem}

\aliascntresetthe{remark}
\crefname{remark}{Remark}{Remarks}

\theoremstyle{plain}
\newaliascnt{corollary}{theorem}

\aliascntresetthe{corollary}
\crefname{corollary}{Corollary}{Corollaries}

\theoremstyle{plain}
\newaliascnt{lemma}{theorem}
\newtheorem{lemma}[lemma]{Lemma}
\aliascntresetthe{lemma}
\crefname{lemma}{Lemma}{Lemmas}

\theoremstyle{plain}
\newaliascnt{proposition}{theorem}

\aliascntresetthe{proposition}
\crefname{proposition}{Proposition}{Propositions}

\theoremstyle{definition}
\newaliascnt{example}{theorem}
\newtheorem{example}[example]{Example}
\aliascntresetthe{example}
\crefname{example}{Example}{Examples}

\theoremstyle{definition}
\newaliascnt{assumption}{theorem}

\aliascntresetthe{assumption}
\crefname{assumption}{Assumption}{Assumptions}

\theoremstyle{definition}
\newaliascnt{problem}{theorem}

\aliascntresetthe{problem}
\crefname{problem}{Problem}{Problems}

\newtheorem*{definition*}{Definition}
\newtheorem*{proposition*}{Proposition} 
\newtheorem*{remark*}{Remark}
\newtheorem*{example*}{Example}
\newtheorem*{problem*}{Problem}
\newtheorem*{question*}{Question}
\newtheorem*{theorem*}{Theorem}
\newtheorem*{lemma*}{Lemma}
\newtheorem*{corollary*}{Corollary}
\newtheorem*{Acknowledgments*}{Acknowledgments}

\renewenvironment{proof}[1][\proofname]{\medskip \noindent {\bfseries #1. }}{\hfill \qedsymbol\medskip}

\usepackage{bbm}
\usepackage{mathrsfs}
\usepackage{comment}
\usepackage{amsmath}
\usepackage{amssymb}

\DeclareRobustCommand{\SkipTocEntry}[5]{}

\newcommand{\mR}{\mathbb{R}}   
\newcommand{\mZ}{\mathbb{Z}}   
\newcommand{\mN}{\mathbb{N}}   

\newcommand{\abs}[1]{\lvert #1 \rvert}  
\newcommand{\norm}[1]{\lVert #1 \rVert}  

\newcommand{\mJ}{\mathsf{J}}

\newcommand{\mS}{\mathbb{S}}

\newcommand{\mF}{\mathscr{F}}

\newcommand{\mE}{\mathfrak{E}} 
\newcommand{\bbE}{\mathbb{E}} 

\newcommand{\calH}{\mathcal{H}}
\newcommand{\mM}{\mathcal{M}}

\newcommand{\calS}{\mathcal{S}}

\newcommand{\bfi}{\mathrm{i}}

\newcommand{\ehat}{\,\widehat{\rule{0pt}{6pt}}\,}

\DeclareMathOperator{\supp}{supp}

\newcommand{\rmd}{\mathrm{d}}
\newcommand{\sfm}{\mathsf{m}}

\usepackage{babel}

\newcommand{\R}{\mathbb{R}}

\renewcommand{\norm}[1]{\lVert #1 \rVert}
\renewcommand{\abs}[1]{\lvert #1 \rvert}

\makeatother

\usepackage{orcidlink}

\usepackage{babel}
\begin{document}
\begin{sloppypar}

\title[Non-negative reconstruction from inconsistent X-ray data]{Non-negative reconstruction from inconsistent X-ray data: a potential-theoretic approach} 

\
\author{Pu-Zhao Kow\,\orcidlink{0000-0002-2990-3591}}
\address{Department of Mathematical Sciences, National Chengchi University, Taipei 116, Taiwan \& Kanazawa University, Kakuma, 920-1192 Kanazawa, Japan}
\email{pzkow@g.nccu.edu.tw}

\author{Suman Kumar Sahoo\,\orcidlink{0000-0002-6459-1597}}
\address{Department of Mathematics
IIT Bombay, Powai, Mumbai, India 400076}
\email{suman@math.iitb.ac.in}

\begin{abstract}
We consider the recovery of a non-negative function from X-ray data that need not lie in the range of the X-ray transform, formulated as a non-negative least-squares problem. 
We show that this problem is equivalent to minimizing a Riesz energy functional and that it always has a unique minimizer within the class of non-negative measures. 
The minimizer is characterized by an obstacle problem for the half-Laplacian, in which the back-projected data act as the obstacle. 
For sufficiently regular data, the minimizer is a H{\"o}lder continuous function and is bounded above by the classical filtered back-projection. 
We also give an example showing that, for general data, the minimizer may fail to be a function.  We draw on tools from the potential-theoretic framework established in \cite{Landkof1972PotentialTheory}.
\end{abstract} 


\maketitle

\tableofcontents



\section{Introduction}

Let $d\ge2$ be an integer. Let $\calS(\mR^{d})$ be the Schwartz class on $\mR^{d}$, and let $\calS(T\mS^{d-1})$ denote the Schwartz space of smooth functions on the tangent bundle 
\begin{equation*}
T\mS^{d-1} := \left\{ (x,\xi)\in\mR^{d}\times\mS^{d-1} : x\cdot\xi=0 \right\}.  
\end{equation*}
whose derivatives decrease rapidly in the first argument. Let $\sigma$ be the surface measure on $\mS^{d-1}$. We recall that $L^{2}(T\mS^{d-1})$ is a Hilbert space equipped with the scalar product 
\begin{equation*}
\begin{aligned}
(g_{1},g_{2})_{L^{2}(T\mS^{d-1})} &:= \int_{\mS^{d-1}} \int_{\xi^{\perp}} g_{1}(x',\xi)\overline{g_{2}(x',\xi)} \,\rmd x' \,\rmd\sigma(\xi) \\ 
&= \int_{\xi^{\perp}\times\mS^{d-1}} g_{1}(x',\xi)\overline{g_{2}(x',\xi)} \,\rmd\sfm_{T\mS^{d-1}}(x',\xi), 
\end{aligned}
\end{equation*}
where $\xi^{\perp}=\left\{x\in\mR^{d}:x\cdot\xi=0\right\}$ and 
\begin{equation*}
\rmd\sfm_{T\mS^{d-1}}(x',\xi)=\rmd\calH^{d-1}|_{\xi^{\perp}}(x')\,\rmd\sigma(\xi). 
\end{equation*} 
The (classical) X-ray transform is the operator 
\begin{equation}
I : \calS(\mR^{d}) \rightarrow \calS(T\mS^{d-1}) ,\quad (If)(x,\xi) := \int_{-\infty}^{\infty}f(x+t\xi)\,\rmd t \quad \text{for all $(x,\xi)\in T\mS^{d-1}$.} \label{eq:ray-transform} 
\end{equation} 
For an accessible introduction to the ray transform, we refer to \cite{Sharafutdinov_book,Natterer2001}, see also the monographs \cite{IlmavirtaXrayNote,PSU23InverseProblems,Sharafutdinov_book}. 
We emphasize in particular that the formal\footnote{See \cite[Exercise~12.10]{IlmavirtaXrayNote} for an example showing that the X-ray transform $I$ does not extend to a bounded operator from $L^{2}(\mR^{d})$ to $L^{2}(T\mS^{d-1})$.} $L^{2}$-adjoint of \eqref{eq:ray-transform} is 
\begin{equation}
I^{*} : \calS(T\mS^{d-1}) \rightarrow \calS(\mR^{d}) ,\quad (I^{*}g)(x) = \int_{\mS^{d-1}} g(P_{\xi}x,\xi)\,\rmd\sigma(\xi) \quad \text{for all $x\in\mR^{d}$,} \label{eq:I-star-g-def}
\end{equation}
where $P_{\xi}x:=x-(x\cdot\xi)\xi$ denotes the orthogonal projection onto $\xi^{\perp}$, and 
\begin{equation}
I^{*}If = 2f*\frac{1}{\abs{\cdot}^{d-1}} = \kappa_{d}(-\Delta)^{-\frac{1}{2}}f \quad \text{for all $f\in\calS(\mR^{d})$} ,\quad \kappa_{d}:= \frac{4\pi^{\frac{d+1}{2}}}{\Gamma(\frac{d-1}{2})}, \label{eq:normal-operator}
\end{equation}
see, e.g., \cite[Chapter~II, Theorem~1.5]{Natterer2001}. 
The last identity in \eqref{eq:normal-operator} can be found in \cite[Theorem~5]{Stinga19fractionalLaplacian}. 

By the Fourier slice theorem, $I$ is injective on $\calS(\mR^{d})$, but it is far from surjective onto $\calS(T\mS^{d-1})$. Two families of conditions are necessary. First, every $g=If$ is even in the direction variable 
\begin{equation*}
g(x,-\xi) = g(x,\xi) \quad \text{for all $(x,\xi)\in T\mS^{d-1}$,} 
\end{equation*}
since $(x,-\xi)$ and $(x,\xi)$ parametrize the same line. Second, for every $k\in\mZ_{+}$, 
\begin{equation}
\int_{\xi^{\perp}} g(x,\xi)(x\cdot \eta)^{k}\,\rmd x = P_{k}(\eta) \quad \text{for all $\xi\in\mS^{d-1}$ and $\eta\in\xi^{\perp}$,} \label{eq:range1}
\end{equation}
for some homogeneous polynomial $P_{k}$ of degree $k$ on $\mR^{d}$ that does not depend on $\xi$. Indeed, for $g=If$ and $\eta\in\xi^{\perp}$ we have $P_{\xi}x\cdot\eta=x\cdot\eta$, so \eqref{eq:range1} holds with 
\begin{equation*}
P_{k}(\eta) = \int_{\mR^{d}} f(x)(x\cdot\eta)^{k}\,\rmd x. 
\end{equation*}
 For compactly supported data these conditions are also sufficient in two dimensions: the X-ray transform is a bijection from $C_{c}^{\infty}(\mR^{2})$ onto the compactly supported smooth functions on the space of lines that satisfy \eqref{eq:range1}, see \cite[Chapter~I, Theorem~6.3]{Helgason2011}. In dimensions $n\ge 3$ the range condition is given by John differential operator, see \cite[Theorem 2.10.1]{Sharafutdinov_book}.
 When $d=2$, lines are hyperplane, and this is the classical range theorem for the Radon transform \cite[Chapter~I, Theorem~2.10]{Helgason2011}. When $d\ge3$, the X-ray transform is overdetermined: the space of lines has dimension $2d-2>d$. It range is then characterized by a system of second-order ultrahyperbolic equations. These equations were discovered by John \cite{John1938} for $d=3$, see \cite[Chapter~I, Theorems~6.5 and 6.8]{Helgason2011}. We refer to the notes to \cite[Chapter~I]{Helgason2011} for the history, for the corresponding results on $\calS(\mR^{d})$, and for an $L^{2}$-version due to Solmon \cite{Solmon1976}. 

In many applications od $X$-ray trasnform, the measured data $g$ are perturbed by noise, discretization, and modeling errors, so they generally violate \eqref{eq:range1}. A Bayesian inference framework can be developed for this setting by assuming that the measurements are contaminated with Gaussian noise, see \cite{monard2019efficient}. 
In this paper, rather than pursuing a Bayesian inference approach, we adopt a potential-theoretic framework by replacing equation $If=g$ with the following constrained least-squares problem: 
\begin{equation}
\norm{If-g}_{L^{2}(T\mS^{d-1})}^{2} \label{eq:energy}
\end{equation}
under the non-negativity constraint $f\ge0$, which is natural since $f$ models an attenuation coefficient or a density.

An interesting feature of this problem is that the nonnegativity constraint naturally gives rise to a free boundary problem. From the perspective of inverse problems, the appearance of such a free boundary raises several natural questions concerning the qualitative properties of the reconstruction. In particular, one may ask how the regularity of the measured data influences the regularity of the reconstructed density, and the geometry of the associated free boundary, and under what conditions the free boundary coincides with the boundary of the support of the reconstructed density. These questions are particularly relevant since the positivity constraint may generate interfaces whose location and geometry are unknown a priori, even when the measured data are smooth.

Our first main result (\Cref{thm:well-posedness}) is to show that, for each $g\in L^{2}(T\mS^{d-1})$, there exists a unique nonnegative measure $\mu_{*}$ that minimizing the energy \eqref{eq:energy} over some suitable space. However, this minimizing problem is ill-posed: the price is that $\mu_{*}$ is a priori only a measure, and \Cref{exa:interesting-example} shows that it need not have a density.

The aim of this paper is to describe $\mu_{*}$ by potential theory. The Euler-Lagrange equation (\Cref{thm:EL}) says that the Riesz potential $U_{1}^{\mu_{*}}$ lies above the backprojection $I^{*}g$ quasi-everywhere (\Cref{def:qe}), with equality on the support of $\mu_{*}$. In other words, $U_{1}^{\mu_{*}}$ solves an obstacle problem for $(-\Delta)^{\frac{1}{2}}$ with obstacle $I^{*}g$. Under regularity and decay assumptions on $g$, this yields a H{\"o}lder continuous minimizing density $f_{*}$, bounded above by the positive part of the filtered backprojection $(-\Delta)^{\frac{1}{2}}I^{*}g$ (\Cref{thm:regularity}). 

\section{Main results}

\subsection{Well-posedness of the minimization problem} 

In this paper, we are interested in the case where the \emph{real-valued} $g\in L^{2}(T\mS^{d-1})$ may not belong to the range of the X-ray transform. Specifically, we study the following constrained minimization problem: 
\begin{equation}
\begin{aligned}
& \text{minimizing} && \mJ_{g}(f):=\norm{If-g}_{L^{2}(T\mS^{d-1})}^{2}, \\ 
& \text{subject to} && f\ge0 \text{ in a suitable space} 
\end{aligned} \label{eq:minimizing-problem-heuristic} 
\end{equation}
The non-negativity constraint $f\ge0$ is natural in many practical applications. 
Using \eqref{eq:normal-operator} and the Plancherel theorem, we obtain 
\begin{equation}
\begin{aligned}
&(If_{1},If_{2})_{L^{2}(T\mS^{d-1})} = (f_{1},I^{*}If_{2})_{L^{2}(\mR^{d})} = \kappa_{d} ((-\Delta)^{-\frac{1}{4}}f_{1},(-\Delta)^{-\frac{1}{4}}f_{2})_{L^{2}(\mR^{d})} \\
&\quad = 2\int_{\mR^{d}} \int_{\mR^{d}} \frac{1}{\abs{x-y}^{d-1}}f_{1}(x)f_{2}(y)\,\rmd x\,\rmd y
\end{aligned} \label{eq:equilibrium-measure} 
\end{equation}
for all $f_{1},f_{2}\in\calS(\mR^{d})$. Note that \eqref{eq:equilibrium-measure} coincides with the \emph{Riesz $(d-1)$-energy} of two Radon measures $\mu_{1}$ and $\mu_{2}$ on $\mR^{d}$, given by (cf. \cite{Goetz2003Riesz})
\begin{equation*}
\bbE_{d-1}(\mu_{1},\mu_{2}) := \iint_{\mR^{d}\times\mR^{d}} \frac{1}{\abs{x-y}^{d-1}}\,\rmd\mu_{1}(x)\,\rmd\mu_{2}(y). 
\end{equation*} 
We emphasize that the Riesz energy is positive definite (cf. \cite[Corollary~3]{Goetz2003Riesz}): 
\begin{equation*}
\bbE_{d-1}(\mu,\mu)>0 \quad \text{for all $\mu\in\mE\setminus\{0\}$.} 
\end{equation*}
Therefore, it is natural to consider the space $\mE$ of Radon measures in $\mM\equiv\mM(\mR^{d})$ with finite energy, that is, 
\begin{equation*}
\mE := \left\{ \mu\in\mM : \norm{\mu_{\pm}}_{\mE}<\infty \right\},\quad \norm{\mu}_{\mE}:= \sqrt{\bbE_{d-1}(\mu,\mu)}, 
\end{equation*} 
where $\mu=\mu_{+}-\mu_{-}$ is the Jordan decomposition. 

We can extend $I$ on $\mE^{+}$ by defining $I\mu$ as the pushforward of $\mu\otimes\sigma$ under the mapping 
\begin{equation*}
\Pi:\mR^{d}\times\mS^{d-1} \rightarrow T\mS^{d-1} ,\quad \Pi(x,\xi)=(P_{\xi}x,\xi). 
\end{equation*}
Specifically, we define $I\mu$ as the pushforward measure $\Pi_{\sharp}(\mu\otimes\sigma)$ on 
\begin{equation*}
\begin{aligned}
(I\mu)(E) &:= (\Pi_{\sharp}(\mu\otimes\sigma))(E) = (\mu\otimes\sigma)\left(\{(x,\xi)\in \mR^{d}\times\mS^{d-1}:\Pi(x,\xi)\in E\}\right) \\ 
&= (\mu\otimes\sigma)\left(\{(x,\xi)\in \mR^{d}\times\mS^{d-1} :(P_{\xi}x,\xi)\in E\}\right)
\end{aligned}
\end{equation*}
for all Borel sets $E\subset T\mS^{d-1}$. Equivalently, for every non-negative Borel measurable function $\Psi$ on $T\mS^{d-1}$, we have 
\begin{equation}
\int_{T\mS^{d-1}}\Psi\,\rmd(I\mu) = \int_{\mS^{d-1}}\int_{\mR^{d}} \Psi(P_{\xi}x,\xi)\,\rmd\mu(x)\,\rmd\sigma(\xi) = \int_{\mR^{d}} I^{*}\Psi\,\rmd\mu. \label{eq:ray-transform-measure} 
\end{equation} 
In particular, if $\rmd\mu(x)=f(x)\,\rmd x$ for some $f\in\calS(\mR^{d})$, then 
\begin{equation*} 
\int_{T\mS^{d-1}}\Psi\,\rmd(I\mu) = \int_{\mR^{d}} I^{*}\Psi(x)f(x)\,\rmd x = (\Psi,If)_{L^{2}(T\mS^{d-1})}, 
\end{equation*} 
showing that this definition recovers the classical X-ray transform \eqref{eq:ray-transform}. 

For each fixed $\xi\in\mS^{d-1}$, we define the slice $(I\mu)_{\xi}$ as the pushforward measure $(P_{\xi})_{\sharp}\mu$ on $\xi^{\perp}$, given by 
\begin{equation*}
(I\mu)_{\xi}(B) := ((P_{\xi})_{\sharp}\mu)(B) = \mu\left(\{x\in\mR^{d}:P_{\xi}x\in B\}\right)
\end{equation*}
for all Borel set $B\subset\xi^{\perp}$. Equivalently, for every non-negative Borel measurable function $\psi$ on $\xi^{\perp}$, we have 
\begin{equation}
\int_{\xi^{\perp}} \psi(x') \,\rmd(I\mu)_{\xi}(x') = \int_{\mR^{d}}\psi(P_{\xi}x)\,\rmd\mu(x). \label{eq:slice-I-mu}
\end{equation}
For every non-negative Borel measurable function $\Psi$ on $T\mS^{d-1}$, taking $\psi=\Psi(\cdot,\xi)$ in \eqref{eq:slice-I-mu} yields 
\begin{equation*}
\int_{\xi^{\perp}} \Psi(x',\xi) \,\rmd(I\mu)_{\xi}(x') = \int_{\mR^{d}}\Psi(P_{\xi}x,\xi)\,\rmd\mu(x). 
\end{equation*}
By Tonelli's theorem, since $\mu$ is $\sigma$-finite and $\sigma$ is finite, we can now show that the slices defined in \eqref{eq:slice-I-mu} assemble to recover \eqref{eq:ray-transform-measure}: 
\begin{equation}
\int_{T\mS^{d-1}} \Psi\,\rmd(I\mu) = \int_{\mS^{d-1}} \int_{\xi^{\perp}} \Psi(y,\xi) \,\rmd(I\mu)_{\xi}(y) \,\rmd\sigma(\xi) \label{eq:slice-definition}
\end{equation}
for all non-negative Borel measurable function $\Psi$ on $T\mS^{d-1}$. 

We formulate the minimization problem as follows: 
\begin{equation}
\begin{aligned}
& \text{minimizing} && \mJ_{g}(\mu):= \norm{I\mu-g}_{L^{2}(T\mS^{d-1})}^{2} \\ 
& \text{subject to} && \mu\in \mE^{+} := \left\{ \mu\in\mE : \mu\ge0 \right\}. 
\end{aligned} \label{eq:main}\tag{P}
\end{equation}
The well-definedness of this problem follows from the following key lemma, which extends \eqref{eq:equilibrium-measure} to measures. 

\begin{lemma}\label{lem:well-definedness} 
If $\mu\in\mE^{+}$, then $I\mu$ admits a non-negative density in $L^{2}(T\mS^{d-1})$, which we denote by $(I\mu)(x',\xi)$ by slight abuse of notation, defined for $\sfm_{T\mS^{d-1}}$-a.e. $(x',\xi)\in T\mS^{d-1}$. Moreover, 
\begin{equation*}
(I\mu_{1},I\mu_{2})_{L^{2}(T\mS^{d-1})} = 2\bbE_{d-1}(\mu_{1},\mu_{2}) 
\end{equation*} 
for all $\mu_{1},\mu_{2}\in\mE^{+}$. 
\end{lemma}

Before proving the existence and uniqueness of a minimizer of \eqref{eq:main}, we note that $\mE$ is not complete with respect to $\norm{\cdot}_{\mE}$, while 
\begin{equation}
\text{$\mE^{+}$ is complete with respect to $\norm{\cdot}_{\mE}$,} \label{eq:complete-energy-space}
\end{equation}
see \cite[Theorem~1.19]{Landkof1972PotentialTheory} and \cite[Theorem~1.18]{Landkof1972PotentialTheory}, respectively\footnote{We briefly clarify that our terminology differs slightly from that of Landkof's monograph \cite{Landkof1972PotentialTheory}. Throughout this paper, we use the term ``measure'' to refer to a ``signed measure'', whereas Landkof uses it to mean a ``non-negative measure'' \cite[page~1]{Landkof1972PotentialTheory}.}. This distinction explains why we restrict the admissible measures in \eqref{eq:main} to be non-negative. 
We are now ready to state our main result. 

\begin{theorem}\label{thm:well-posedness} 
For every $g\in L^{2}(T\mS^{d-1})$, the minimization problem \eqref{eq:main} admits a unique minimizer $\mu_{*}\in\mE^{+}$. 
\end{theorem}

\subsection{Euler-Lagrange equation} 

We now recall some notions, which can be found in \cite[Chapter~II]{Landkof1972PotentialTheory}. By \cite[Theorem~2.1]{Landkof1972PotentialTheory}, for every compact set $K\subset\mR^{d}$, 
\begin{equation}
\nu(K)=0 \text{ for all $\nu\in\mE^{+}$} \quad \text{if and only if} \quad {\rm Cap}_{1}(K)=0, \label{eq:Lan-Thm-2.1}
\end{equation}
where ${\rm Cap}_{1}$ denotes the $1$-capacity. For an arbitrary set $E\subset\mR^{d}$, we define the inner capacity 
\begin{equation*}
\underline{{\rm Cap}_{1}}(E) := \sup_{K\subset E:\text{$K$ is compact}}{\rm Cap}_{1}(K) 
\end{equation*}
and the outer capacity 
\begin{equation*}
\overline{{\rm Cap}_{1}}(E) := \inf_{G\supset E:\text{$G$ is open}}\underline{{\rm Cap}_{1}}(G). 
\end{equation*} 

\begin{definition*} 
A set $E$ is said to be \emph{polar} if $\overline{{\rm Cap}_{1}}(E)=0$. 
\end{definition*}

\begin{definition*} 
If $\underline{{\rm Cap}_{1}}(E)=\overline{{\rm Cap}_{1}}(E)$, then the set $E$ will be called \emph{capacitable} and we denote 
\begin{equation*}
{\rm Cap}_{1}(E) = \underline{{\rm Cap}_{1}}(E)=\overline{{\rm Cap}_{1}}(E). 
\end{equation*} 
\end{definition*} 

It was shown in \cite[Theorem~2.8]{Landkof1972PotentialTheory} that all Borel sets in $\mR^{d}$ are capacitable. It is also useful to note that each $\nu\in\mE^{+}$ puts no mass on sets of capacity zero, more precisely, 
\begin{equation}
\text{if $E$ is a Borel set with ${\rm Cap}_{1}(E)=0$, then $\nu(E)=0$ for all $\nu\in\mE^{+}$.} \label{eq:capacity-zero} 
\end{equation} 
For each $R>0$, the measure $\mathcal{L}^{d}|_{B_{R}}$ belongs to $\mE^{+}$. By \eqref{eq:Lan-Thm-2.1} and \eqref{eq:capacity-zero}, 
\begin{equation}
\text{polar sets are Lebesgue-null.} \label{eq:polar-set-Lebesgue-null} 
\end{equation} 
However, the converse of \eqref{eq:polar-set-Lebesgue-null} does not hold in general, see \eqref{eq:Lebesgue-null-not-polar} for a counterexample. We now introduce the following definition, taken from the paragraph following \cite[Theorem~2.5]{Landkof1972PotentialTheory}: 

\begin{definition}\label{def:qe} 
If a property holds at every point of $\mR^{d}$ except possibly on a set of zero outer capacity, we say that it holds \emph{quasi-everywhere} (abbreviated as ``q.e.'' hereafter). 
\end{definition}

For $g\in L^{2}(T\mS^{d-1})$, we fix a Borel representative and define
\begin{equation}
(I^{*}g_{\pm})(x) := \int_{\mS^{d-1}} g_{\pm}(P_{\xi}x,\xi)\,\rmd\sigma(\xi)
\in [0,\infty] \quad \text{for all $x\in\mR^{d}$,} \label{eq:Borel-representative-I-adj}
\end{equation}
where $g_{+}=\max\{g,0\}$ and $g_{-}=-\min\{g,0\}$. 
We now show that $I^{*}g:=I^{*}g_{+}-I^{*}g_{-}$ is well defined q.e. and independent of the choice of representative. We begin with the following lemma. 

\begin{lemma}\label{lem:capacity}
Let $u$ be a Borel function on $\mathbb{R}^{d}$.
\begin{enumerate}
\renewcommand{\labelenumi}{\theenumi}
\renewcommand{\theenumi}{(\roman{enumi})} 
\item\label{itm:capacity-a} If $u$ takes values in $[-\infty,\infty]$, $u\in L^{1}(\nu)$ and
\begin{equation*}
\int_{\mR^{d}} u\,\rmd\nu \ge 0 \quad \text{for all $\nu\in\mE^{+}$,} 
\end{equation*}
then $u\ge 0$ q.e. 
\item\label{itm:capacity-b} If $u$ takes values in $[0,\infty]$ and 
\begin{equation*}
\int_{\mR^{d}} u\,\rmd\nu<\infty \quad \text{for all $\nu\in\mE^{+}$,}
\end{equation*}
then $u<\infty$ q.e. 
\end{enumerate}
\end{lemma}

Since $g_{\pm}\circ\Pi$ are Borel measurable, Tonelli's theorem implies that $I^{*}g_{\pm}$ are also Borel measurable. 
By \eqref{eq:ray-transform-measure} and \Cref{lem:well-definedness}, 
\begin{equation*}
\int_{\mathbb{R}^{d}} I^{*}g_{\pm}\,\rmd\nu = (g_{\pm}, I\nu)_{L^{2}(T\mS^{d-1})}
\le \norm{g}_{L^{2}(T\mS^{d-1})}\norm{I\nu}_{L^{2}(T\mS^{d-1})} < \infty
\quad \text{for all $\nu\in\mE^{+}$.} 
\end{equation*} 
Consequently, by \Cref{lem:capacity}\ref{itm:capacity-b}, $I^{*}g_{\pm}<\infty$ outside a polar set $N_{g}$, i.e., $\overline{{\rm Cap}_{1}}(N_{g})=0$. 
Let $\tilde{g}$ be another Borel representative, so $\tilde{g}=g$ ($\sfm_{T\mS^{d-1}}$-a.e.), then 
\begin{equation*}
w := I^{*}\abs{g-\tilde{g}} \ge 0. 
\end{equation*}
satisfies 
\begin{equation*}
\int w\,\rmd\nu = (\abs{g-\tilde{g}},I\nu)_{L^{2}(T\mS^{d-1})}=0 \quad \text{for all $\nu\in\mE^{+}$.} 
\end{equation*}
By \Cref{lem:capacity}\ref{itm:capacity-a}, we see that $w=0$ q.e. At every point where $w=0$, the integrals defining $I^{*}g_{\pm}$ and $I^{*}\tilde{g}_{\pm}$ coincide. Hence, we conclude the following: 

\begin{lemma}\label{lem:well-defined-qe}
For each $g\in L^{2}(T\mS^{d-1})$, $I^{*}g:=I^{*}g_{+}-I^{*}g_{-}$ is well defined q.e. and independent of the choice of representative. 
\end{lemma}

For $\mu\in\mE^{+}$, we define the potential
\begin{equation*}
U_{1}^{\mu}(x) := 2\int_{\mR^{d}} \frac{1}{\abs{x-y}^{d-1}}\,\rmd\mu(y) \in [0,\infty]
\quad \text{for all $x\in\mR^{d}$,} 
\end{equation*}
which is lower semicontinuous and, by Tonelli's theorem and \Cref{lem:well-definedness}, satisfies
\begin{equation}
\int_{\mR^{d}} U_{1}^{\mu}\,\rmd\nu = 2\,\bbE_{d-1}(\mu,\nu) = (I\mu, I\nu)_{L^{2}(T\mS^{d-1})}
\quad \text{for all $\nu\in\mE^{+}$,} \label{eq:representative-normal}
\end{equation}
that is, $U_{1}^{\mu}$ is the canonical pointwise representative of $I^{*}I\mu$. 
We are now ready to state the Euler-Lagrange equation satisfied by the minimizer in the following theorem. 

\begin{theorem}\label{thm:EL} 
For every $g\in L^{2}(T\mS^{d-1})$, let $\mu_{*}$ denote the unique minimizer of \eqref{eq:main} over $\mE^{+}$, whose existence and uniqueness are established in \Cref{thm:well-posedness}. Then 
\begin{equation*}
U_{1}^{\mu_{*}} \ge I^{*}g \text{ q.e.} \quad\text{and}\quad \int( U_{1}^{\mu_{*}} - I^{*}g)\,\rmd\mu_{*} = 0. 
\end{equation*} 
\end{theorem}

\begin{remark*}
In view of \eqref{eq:capacity-zero}, the function $U_{1}^{\mu_{*}}-I^{*}g$ is nonnegative $\mu_{*}$-a.e. and has vanishing $\mu_{*}$-integral. Consequently, 
\begin{equation}
U_{1}^{\mu_{*}} = I^{*}g \quad \text{$\mu_{*}$-a.e.} \label{eq:contact-mu-ae}
\end{equation} 
If $g_{+}\in L^{\infty}(T\mS^{d-1})$, choose the Borel representative so that $g_{+}\le\norm{g_{+}}_{L^{\infty}(T\mS^{d-1})}$ \emph{everywhere}. Then \eqref{eq:Borel-representative-I-adj} yields 
\begin{equation*}
I^{*}g_{+}(x) \le \abs{\mS^{d-1}}\norm{g_{+}}_{L^{\infty}(T\mS^{d-1})} =: M. 
\end{equation*} 
By \Cref{lem:well-defined-qe} and \eqref{eq:capacity-zero}, we conclude that  
\begin{equation*}
U_{1}^{\mu_{*}} \le M \quad \text{$\mu_{*}$-a.e.} 
\end{equation*} 
Consequently, by the first maximum principle for potential theory \cite[Theorem~1.10]{Landkof1972PotentialTheory}, we conclude that 
\begin{equation*}
U_{1}^{\mu_{*}}(x) \le M \quad \text{for all $x\in\mR^{d}$.}
\end{equation*}
\end{remark*}

\subsection{Regularity of minimizer}

We now show that a suitable regularity assumption on $g$ guarantees that the unique minimizer $\mu_{*}$ in \Cref{thm:well-posedness} admits an absolutely continuous representative.

\begin{theorem}\label{thm:regularity}
Let $d\ge2$ and let $g\in L^{2}(T\mS^{d-1})$ satisfy 
\begin{equation}
\norm{g}_{\dot{H}_{y}^{1/2}}^{2} := \int_{\mS^{d-1}}\int_{\xi^{\perp}} \abs{\eta}\abs{\hat{g}(\eta,\xi)}^{2}\,\rmd\eta\,\rmd\sigma(\xi) < \infty. \label{eq:g-H-half}
\end{equation}
Suppose that there exists a constant $M_{1}>0$ and a Borel representative of $g$ such that  
\begin{equation}
\norm{g(\cdot,\xi)}_{C^{1,1}(\xi^{\perp})} := \sup_{\xi^{\perp}}\abs{g(\cdot,\xi)} + \sup_{\xi^{\perp}}\abs{\nabla_{\xi^{\perp}}g(\cdot,\xi)} + {\rm Lip}\,(\nabla_{\xi^{\perp}}g(\cdot,\xi)) \le M_{1}. \label{eq:G1} 
\end{equation}
for $\sigma$-a.e. $\xi\in\mS^{d-1}$, and 
\begin{equation}
\lim_{R\rightarrow\infty} \sup_{\xi\in\mS^{d-1}} \sup_{y\in\xi^{\perp},\abs{y}\ge R} \abs{g(y,\xi)} = 0 \label{eq:decay-Ig}
\end{equation} 
Then the unique minimizer $\mu_{*}$ of \eqref{eq:main} over $\mE^{+}$ has a representation 
\begin{equation}
\rmd\mu_{*} = f_{*}\,\rmd x \label{eq:density-minimizer}
\end{equation}
for some $f_{*}\in L^{2}(\mR^{d})\cap L^{\infty}(\mR^{d}) \cap \bigcap_{0<\alpha<\frac{1}{2}}C_{\rm loc}^{0,\alpha}(\mR^{d})$, satisfying 
\begin{equation*}
0 \le f_{*} \le \kappa_{d}^{-1}\left((-\Delta)^{\frac{1}{2}}I^{*}g\right)_{+}\chi_{\{I^{*}g>0\}} ,\quad \norm{f_{*}}_{L^{2}(\mR^{d})} \le \kappa_{d}^{-1}(2\pi\abs{\mS^{d-2}})^{\frac{1}{2}}\norm{g}_{\dot{H}_{y}^{1/2}}. 
\end{equation*}
In view of \eqref{eq:density-minimizer}, we slightly abuse notation by writing
\begin{equation}
U^{f_{*}} := U^{\mu_{*}} \quad \text{in $\mR^{d}$.}
\end{equation} 
In particular, $f_{*}$ is the unique minimizer of $\mJ_{g}$ over $\{f\in L^{2}(\mR^{d}) : f\ge0\}\cap\mE^{+}$, satisfying $U^{f_{*}}\in \bigcap_{0<\alpha<\frac{1}{2}}C_{\rm loc}^{1,\alpha}(\mR^{d})$ and the linear complementarity problem 
\begin{equation*}
U_{1}^{f_{*}}\ge I^{*}g ,\quad f_{*}\ge0 ,\quad f_{*}(U_{1}^{f_{*}}-I^{*}g)=0 
\end{equation*}
holds at every point of $\mR^{d}$. Moreover, $\supp\,(f_{*})\subset\{I^{*}g>0\}$. 
\end{theorem}

We now demonstrate the optimality of \Cref{thm:regularity} by constructing an example of $g\in L^{2}(T\mS^{d-1})$ for which the unique minimizer $\mu_{*}$ in \Cref{thm:well-posedness} cannot be represented by a density in $L_{\rm loc}^{1}(\mR^{d})$. 
One possible approach to constructing such examples is based on Frostman's lemma. We recall the following version from \cite[Theorem~8.8]{Mattila1995Measures}: Let $A\subset\mR^{d}$ be a Borel set and let $0<s<d$. The $s$-dimensional Hausdorff measure of $A$ is positive if and only if there exists a non-negative Radon measure $\upsilon$ supported on $A$ such that $0<\upsilon(\mR^{d})<\infty$ and 
\begin{equation}
\upsilon(B_{r}(x))\le r^{s} \quad \text{for all $x\in\mR^{d}$ and $r>0$}. \label{eq:Forostman}
\end{equation}
By the layer-cake formula (cf. \cite[Theorem~1.15]{Mattila1995Measures}), for each $x$, 
\begin{equation*}
\begin{aligned}
& \int_{\mR^{d}}\frac{1}{\abs{x-y}^{d-1}}\,\rmd\upsilon(y) = \int_{0}^{\infty}\upsilon\left(\{y:\abs{x-y}^{1-d}\ge t\}\right)\,\rmd t \\ 
&\quad = \int_{0}^{\infty}\upsilon\left(\{y:\abs{x-y}\le t^{-\frac{1}{d-1}}\}\right)\,\rmd t \\
&\quad = \int_{0}^{1} \overbrace{\upsilon\left(B_{t^{-\frac{1}{d-1}}}(x)\right)}^{\le\upsilon(\mR^{d})}\,\rmd t + \int_{1}^{\infty} \overbrace{\upsilon\left(B_{t^{-\frac{1}{d-1}}}(x)\right)}^{\le t^{-\frac{s}{d-1}}}\,\rmd t \\ 
&\quad \le \upsilon(\mR^{d}) + \frac{d-1}{s-(d-1)}
\end{aligned}
\end{equation*}
provided $s>d-1$. Consequently, together with \Cref{lem:well-definedness}, we have the following:  
\begin{equation*}
\frac{1}{2}\norm{I\upsilon}_{L^{2}(T\mS^{d-1})}^{2} = \norm{\upsilon}_{\mE}^{2} \le \upsilon(\mR^{d})\left(\upsilon(\mR^{d}) + \frac{d-1}{s-(d-1)}\right) < \infty. 
\end{equation*}
Therefore, choosing $g=I\upsilon$ in \eqref{eq:main} makes $\upsilon$ the unique minimizer over $\mE^{+}$, with $\mJ_{g}(\upsilon)=0$. 

\begin{example}\label{exa:interesting-example}
We now present a concrete example illustrating the strategy described above. Let $\mathcal{C}\subset[0,1]$ denote the standard middle-third Cantor set, and let $\nu_{\mathcal{C}}$ denote the associated Cantor measure (i.e., the Cantor distribution). Set 
\begin{equation*}
A := \mathcal{C}\times[0,1]^{d-1} ,\quad \upsilon:=c \nu_{\mathcal{C}}\otimes\mathcal{L}^{d-1}|_{[0,1]^{d-1}}
\end{equation*}
where $c>0$ is a normalizing constant and $\mathcal{L}^{d-1}|_{[0,1]^{d-1}}$ denotes the restriction of the Lebesgue measure to $[0,1]^{d-1}$. Since 
\begin{equation*}
\nu_{\mathcal{C}}((a,b)) \le C\abs{b-a}^{\frac{\log2}{\log3}} \quad \text{for intervals $(a,b)$,} 
\end{equation*}
we can choose $c>0$ sufficiently small so that $\upsilon$ satisfies \eqref{eq:Forostman} for $s=d-1+\frac{\log 2}{\log 3}$. 
\end{example}

The non-negative measure $\upsilon$ constructed in \Cref{exa:interesting-example} is not absolutely continuous with respect to Lebesgue measure:
\begin{equation}
\upsilon(A)>0 \quad \text{while} \quad \mathcal{L}^{d}(A) = \mathcal{L}^{1}(\mathcal{C})=0, \label{eq:Lebesgue-null-not-polar}
\end{equation}
in other words, $A$ is Lebesgue-null but not polar. 
Hence, $\upsilon$ cannot be represented by a density in $L_{\mathrm{loc}}^{1}(\mR^{d})$.

\section{Proof of the main results} 

We begin by proving \Cref{lem:well-definedness}, which is essential for ensuring that \eqref{eq:main} is well-defined. 

\begin{proof}[Proof of \Cref{lem:well-definedness}]
Let $\mu_R$ denote the restriction of $\mu$ to $B_R$, where $R>0$. 
By \cite[Chapter~II, Theorem~1.1]{Natterer2001}, we have 
\begin{equation*}
((I\mu_{R})_{\xi})\ehat(y') = ((P_{\xi})_{\sharp}\mu_{R})\ehat(y') = (2\pi)^{\frac{1}{2}}(\mu_{R})\ehat(y') \quad \text{for every $y'\in\xi^{\perp}$,} 
\end{equation*}
where $\ehat$ denotes the Fourier transform on $\xi^{\perp}\cong\mR^{d-1}$, normalized as 
\begin{equation*}
\hat{f}(y') = (2\pi)^{-\frac{d-1}{2}}\int_{\xi^{\perp}}e^{-\bfi y'\cdot x'}f(x')\,\rmd x' \quad \text{for all $f\in\calS(\xi^{\perp})$.}  
\end{equation*} 
Since $\mu_{R}$ is a finite, compactly supported measure, the polar coordinate identity in \cite[Chapter~VII, (2.8)]{Natterer2001}, which is a special case of the slice identity in \Cref{lem:flag-identity}, applies: 
\begin{equation*}
\int_{\mS^{d-1}}\int_{\xi^{\perp}} \abs{(\mu_{R})\ehat(y')}^{2}\,\rmd y' \,\rmd\xi = \abs{\mS^{d-2}}\int_{\mR^{d}}\abs{y}^{-1}\abs{(\mu_{R})\ehat(y)}^{2}\,\rmd y, 
\end{equation*}
where $\abs{\mS^{d-2}}=2\pi^{\frac{d-1}{2}}/\Gamma(\frac{d-1}{2})$. Consequently, for $\sigma$-a.e. $\xi\in\mS^{d-1}$, the measure $(I\mu_{R})_{\xi}$ admits a density in $L^{2}(\xi^{\perp})$, which we also denote by $(I\mu_{R})_{\xi}(x')$ by slight abuse of notation, defined for $\calH^{d-1}|_{\xi^{\perp}}$-a.e. $x'$, such that 
\begin{equation*}
\begin{aligned}
& \int_{\mS^{d-1}}\int_{\xi^{\perp}} \abs{(I\mu_{R})_{\xi}(x')}^{2}\,\rmd x' \,\rmd\xi = \int_{\mS^{d-1}}\int_{\xi^{\perp}} \abs{((I\mu_{R})_{\xi})\ehat(y')}^{2}\,\rmd y' \,\rmd\xi \\
&\quad = \kappa_{d} \int_{\mR^{d}}\abs{y}^{-1}\abs{(\mu_{R})\ehat(y)}^{2}\,\rmd y = 2\norm{\mu_{R}}_{\mE}^{2}, 
\end{aligned}
\end{equation*}
where the last equality follows from \cite[Theorem~3.10]{Mattila2015FourierAnalysis}. 

For each $R>0$, the measure $I\mu_{R}$ is finite. By the computation above, 
\begin{equation*}
(I\mu_{R})_{\xi} \ll \calH^{d-1}|_{\xi^{\perp}} \quad \text{for $\sigma$-a.e. $\xi$,} 
\end{equation*}
and hence \eqref{eq:slice-definition} yields $I\mu_{R}\ll\sfm_{T\mS^{d-1}}$. By the Radon-Nikodym theorem, there exists a non-negative Borel function $h_{R}$ on $T\mS^{d-1}$, with 
\begin{equation*}
I\mu_{R} = h_{R}\sfm_{T\mS^{d-1}}. 
\end{equation*}
By \eqref{eq:slice-definition}, we see that $h_{R}(\cdot,\xi)$ is a density of $(I\mu_{R})_{\xi}$ for $\sigma$-a.e. $\xi$, so that 
\begin{equation*}
\norm{h_{R}}_{L^{2}(T\mS^{d-1})}^{2} = 2\norm{\mu_{R}}_{\mE}^{2} 
\end{equation*}
by Tonelli's theorem. Since $I\mu_{R}$ is non-decreasing in $R$, so is $h_{R}$ ($\sfm_{T\mS^{d-1}}$-a.e.), and $h:=\sup_{R}h_{R}$ satisfies 
\begin{equation*}
I\mu = h\sfm_{T\mS^{d-1}} \quad \text{and} \quad \norm{h}^{2}_{L^{2}(T\mS^{d-1})} = 2\norm{\mu}_{\mE}^{2} 
\end{equation*}
by monotone convergence theorem. By slight abuse of notation, we denote by 
\begin{equation*}
(I\mu)(x',\xi) = h(x',\xi) \quad \text{for $\sfm_{T\mS^{d-1}}$-a.e. $(x',\xi)\in T\mS^{d-1}$}
\end{equation*}
and write 
\begin{equation*}
\norm{I\mu}_{L^{2}(T\mS^{d-1})}^{2} = 2\norm{\mu}_{\mE}^{2}. 
\end{equation*} 
Note that Schwartz-Bunyakovsky inequality (\cite[Chapter~1, page~82]{Landkof1972PotentialTheory}) yields 
\begin{equation*}
\bbE_{d-1}(\mu_{1},\mu_{2}) \le \norm{\mu_{1}}_{\mE}\norm{\mu_{2}}_{\mE} < \infty \quad \text{for all $\mu_{1},\mu_{2}\in\mE^{+}$.} 
\end{equation*}
Finally, for each $\mu_{1},\mu_{2}\in\mE^{+}$, we see that 
\begin{equation*}
\begin{aligned}
&\frac{1}{2}\norm{I\mu_{1}}_{L^{2}(T\mS^{d-1})}^{2} + \frac{1}{2}\norm{I\mu_{2}}_{L^{2}(T\mS^{d-1})}^{2} + (I\mu_{1},I\mu_{2})_{L^{2}(T\mS^{d-1})} \\ 
&\quad = \frac{1}{2}\norm{I\mu_{1}+I\mu_{2}}_{L^{2}(T\mS^{d-1})}^{2} = \frac{1}{2}\norm{I(\mu_{1}+\mu_{2})}_{L^{2}(T\mS^{d-1})}^{2} \\
&\quad = \bbE_{d-1}(\mu_{1}+\mu_{2},\mu_{1}+\mu_{2}) = \norm{\mu_{1}}_{\mE}^{2} + \norm{\mu_{2}}_{\mE}^{2} + 2\bbE_{d-1}(\mu_{1},\mu_{2}), 
\end{aligned}
\end{equation*}
and hence we conclude our lemma. 
\end{proof}

We now establish \Cref{lem:capacity}, which concerns the notion of quasi-everywhere (q.e.). 

\begin{proof}[Proof of \Cref{lem:capacity}\ref{itm:capacity-a}] 
Suppose, for the sake of contradiction, that $\{u<0\}$ is non-polar, that is, 
\begin{equation*}
{\rm Cap}_{1}(\{u<0\}) = \overline{{\rm Cap}_{1}}(\{u<0\}) >0. 
\end{equation*} 
Write $\{u<0\}=\bigcup_{k\in\mN}\{u\le-1/k\}$. From the countable subadditivity of the outer capacity \cite[page~145]{Landkof1972PotentialTheory}, there exists $k_{0}\in\mN$ such that 
\begin{equation*}
{\rm Cap}_{1}(\{u\le-1/k_{0}\}) = \overline{{\rm Cap}_{1}}(\{u\le-1/k_{0}\})>0. 
\end{equation*} 
Then there exists a compact set $K\subset\{u\le-1/k_{0}\}$ with 
\begin{equation*}
{\rm Cap}_{1}(K) > 0. 
\end{equation*}
By \eqref{eq:Lan-Thm-2.1}, there exists $\nu\in\mE^{+}$ such that $\nu(K)>0$. Note that 
\begin{equation*}
\nu_{K} := \nu|_{K} \in\mE^{+} ,\quad \text{since } \norm{\nu_{K}}_{\mE} \le \norm{\nu}_{\mE} < \infty. 
\end{equation*}
Then 
\begin{equation*}
\int u\,\rmd\nu_{K} = \int_{K} u \,\rmd\nu \le -\frac{\nu(K)}{k_{0}} < 0, 
\end{equation*}
which is a contradiction. 
\end{proof}

\begin{proof}[Proof of \Cref{lem:capacity}\ref{itm:capacity-b}] 
The same argument applied to the Borel set $\{u=\infty\}$ yields a compact $K\subset\{u=\infty\}$ and $\nu\in\mE^{+}$ with $\nu(K)>0$, so that 
\begin{equation*} 
\int u\,\rmd\nu_{K}=\infty, 
\end{equation*} 
a contradiction. 
\end{proof} 

We now establish the well-posedness of \eqref{eq:main} in \Cref{thm:well-posedness}. 

\begin{proof}[Proof of \Cref{thm:well-posedness}]
We first prove that the minimization problem \eqref{eq:main} admits a minimizer $\mu_{*}\in\mE^{+}$. Let $\{\mu_{n}\}_{n\in\mN}$ be a minimizing sequence in $\mE^{+}$. Since $\mE^{+}$ is a convex cone, we have 
\begin{equation*}
\frac{1}{2}(\mu_{n}+\mu_{m}) \in \mE^{+} \quad \text{for all $n,m\in\mN$.} 
\end{equation*} 
Recall the parallelogram identity in $\norm{\cdot}_{L^{2}(T\mS^{d-1})}$:  
\begin{equation}
\norm{h_{1}+h_{2}}_{L^{2}(T\mS^{d-1})}^{2} + \norm{h_{1}-h_{2}}_{L^{2}(T\mS^{d-1})}^{2} = 2\norm{h_{1}}_{L^{2}(T\mS^{d-1})}^{2} + 2\norm{h_{2}}_{L^{2}(T\mS^{d-1})}^{2} \label{eq:parallelogram}
\end{equation} 
By \Cref{lem:well-definedness}, choosing $h_{1}=\frac{1}{2}(I\mu_{n}-g)$ and $h_{2}=\frac{1}{2}(I\mu_{m}-g)$ in the parallelogram identity \eqref{eq:parallelogram} yields 
\begin{equation*}
\begin{aligned}
& \frac{1}{2}\mJ_{g}(\mu_{n}) + \frac{1}{2}\mJ_{g}(\mu_{m}) = \mJ_{g}\left(\frac{1}{2}(\mu_{n}+\mu_{m})\right) + \frac{1}{4}\norm{I(\mu_{n}-\mu_{m})}_{L^{2}(T\mS^{d-1})}^{2} \\ 
&\quad \ge \inf_{\mu\in\mE^{+}}\mJ_{g}(\mu) + \frac{1}{2}\norm{\mu_{n}-\mu_{m}}_{\mE}^{2}. 
\end{aligned}
\end{equation*}
It follows that 
\begin{equation*}
\limsup_{m,n\rightarrow\infty}\frac{1}{2}\norm{\mu_{n}-\mu_{m}}_{\mE}^{2} \le \frac{1}{2}\lim_{n\rightarrow\infty}\mJ_{g}(\mu_{n}) + \frac{1}{2}\lim_{m\rightarrow\infty}\mJ_{g}(\mu_{m}) - \inf_{\mu\in\mE^{+}}\mJ_{g}(\mu) = 0. 
\end{equation*}
Thus, $\{\mu_{n}\}_{n\in\mN}$ is Cauchy with respect to the energy norm. By \eqref{eq:complete-energy-space}, there exists $\mu_{*}\in\mE^{+}$ such that 
\begin{equation*}
\overbrace{\lim_{n\rightarrow\infty}\norm{I\mu_{n}-I\mu_{*}}_{L^{2}(T\mS^{d-1})}^{2}}^{\text{by \Cref{lem:well-definedness}}} = 2\lim_{n\rightarrow\infty}\norm{\mu_{n}-\mu_{*}}_{\mE}^{2}=0. 
\end{equation*}
Consequently, 
\begin{equation*}
\inf_{\mu\in\mE^{+}}\mJ_{g}(\mu)=\lim_{n\rightarrow\infty}\mJ_{g}(\mu_{n})=\mJ_{g}(\mu_{*})
\end{equation*} 
which shows that $\mu_{*}$ is a minimizer of \eqref{eq:main} over $\mE^{+}$. 

We next prove uniqueness. Suppose that $\tilde{\mu}_{*}$ is another minimizer of \eqref{eq:main} over $\mE^{+}$. Applying the parallelogram identity \eqref{eq:parallelogram} with $h_{1}=\frac{1}{2}(I\mu_{*}-g)$ and $h_{2}=\frac{1}{2}(I\tilde{\mu}_{*}-g)$ yields 
\begin{equation*}
\begin{aligned}
& \inf_{\mu\in\mE^{+}}\mJ_{g}(\mu) = \frac{1}{2}\mJ_{g}(\mu_{*}) + \frac{1}{2}\mJ_{g}(\tilde{\mu}_{*}) = \mJ_{g}\left(\frac{1}{2}(\mu_{*}+\tilde{\mu}_{*})\right) + \frac{1}{4}\norm{I(\mu_{*}-\tilde{\mu}_{*})}_{L^{2}(T\mS^{d-1})}^{2} \\ 
&\quad \ge \inf_{\mu\in\mE^{+}}\mJ_{g}(\mu) + \frac{1}{2}\norm{\mu_{*}-\tilde{\mu}_{*}}_{\mE}^{2}. 
\end{aligned}
\end{equation*}
Since $\norm{\cdot}_{\mE}$ is a norm on $\mE$, $\mu_{*}=\tilde{\mu}_{*}$, establishing uniqueness. 
\end{proof}

We now derive the associated Euler-Lagrange equation by proving \Cref{thm:EL}. 

\begin{proof}[Proof of \Cref{thm:EL}] 
For each $\epsilon>0$ and $\nu\in\mE^{+}$, note that 
\begin{equation*}
0 \le \mJ_{g}(\mu_{*}+\epsilon\nu) - \mJ_{g}(\mu_{*}) = 2\epsilon(I\mu_{*}-g,I\nu)_{L^{2}(T\mS^{d-1})} + 2\epsilon^{2}\norm{\nu}_{\mE}^{2}. 
\end{equation*}
Dividing by $\epsilon$ and letting $\epsilon\searrow0$ yields 
\begin{equation}
(I\mu_{*}-g,I\nu)_{L^{2}(T\mS^{d-1})} \ge 0 \quad \text{for all $\nu\in\mE^{+}$.} \label{eq:EL1a} 
\end{equation} 
On the other hand, for each $0<\epsilon<1$, we see that 
\begin{equation*}
0 \le \mJ_{g}(\mu_{*}\pm\epsilon\mu_{*}) - \mJ_{g}(\mu_{*}) = \pm2\epsilon(I\mu_{*}-g,I\mu_{*})_{L^{2}(T\mS^{d-1})} + 2\epsilon^{2}\norm{\mu_{*}}_{\mE}^{2}. 
\end{equation*}
Dividing by $\epsilon$ and letting $\epsilon\searrow0$ yields 
\begin{equation}
(I\mu_{*}-g,I\mu_{*})_{L^{2}(T\mS^{d-1})}=0. \label{eq:EL1b} 
\end{equation}

In view of \Cref{lem:well-defined-qe}, set $u:=U_{1}^{\mu_{*}}-I^{*}g$ q.e. We define $u=0$ on the exceptional polar set. Since $U_{1}^{\mu_{*}}$ is lower semi-continuous and hence Borel measurable, and we have fixed a Borel representative of $I^{*}g$, it follows that $u$ is Borel measurable. Hence, 
\begin{equation}
\abs{u} \le U_{1}^{\mu_{*}} + I^{*}g_{+} + I^{*}g_{-} \quad \text{in $\mR^{d}$.} \label{eq:u-L1-a}
\end{equation}
By \eqref{eq:representative-normal} and \Cref{lem:well-definedness}, we have 
\begin{equation}
\int_{\mR^{d}} U_{1}^{\mu_{*}}\,\rmd\nu = (I\mu_{*}, I\nu)_{L^{2}(T\mS^{d-1})} \le \norm{I\mu_{*}}_{L^{2}(T\mS^{d-1})}\norm{I\nu}_{L^{2}(T\mS^{d-1})} < \infty. \label{eq:u-L1-b} 
\end{equation} 
By \eqref{eq:ray-transform-measure} and \Cref{lem:well-definedness}, we have 
\begin{equation}
\int I^{*}g_{\pm}\,\rmd\nu = (g_{\pm},I\nu)_{L^{2}(T\mS^{d-1})} \le \norm{g}_{L^{2}(T\mS^{d-1})}\norm{I\nu}_{L^{2}(T\mS^{d-1})} < \infty. \label{eq:u-L1-c} 
\end{equation}
Combining \eqref{eq:u-L1-a}, \eqref{eq:u-L1-b} and \eqref{eq:u-L1-c}, we know that $u\in L^{1}(\nu)$. 

By \eqref{eq:capacity-zero}, \eqref{eq:u-L1-b} and \eqref{eq:u-L1-c}, we have  
\begin{equation*}
\int u\,\rmd\nu = (I\mu_{*}-g,I\nu)_{L^{2}(T\mS^{d-1})}\overset{\eqref{eq:EL1a}}{\ge}0 \quad\text{for all $\nu\in\mE^{+}$.} 
\end{equation*}
It follows from \Cref{lem:capacity}\ref{itm:capacity-a} that $u\ge0$ q.e., or equivalently, 
\begin{equation}
U_{1}^{\mu_{*}} \ge I^{*}g \quad \text{q.e.} \label{eq:EL2a} 
\end{equation} 
On the other hand, another application of \eqref{eq:capacity-zero}, \eqref{eq:u-L1-b} and \eqref{eq:u-L1-c} yields 
\begin{equation*}
\int u\,\rmd\mu_{*} = (I\mu_{*}-g,I\mu_{*})_{L^{2}(T\mS^{d-1})}\overset{\eqref{eq:EL1b}}{=}0, 
\end{equation*}
that is, 
\begin{equation}
\int( U_{1}^{\mu_{*}} - I^{*}g)\,\rmd\mu_{*} = 0. \label{eq:EL2b} 
\end{equation}
The desired conclusion now follows from \eqref{eq:EL2a} and \eqref{eq:EL2b}. 
\end{proof}

The proof of \Cref{thm:regularity} is rather lengthy, so we divide it into several lemmas. 

\begin{lemma}\label{lem:C11-obstacle}
Assume \eqref{eq:G1}. Then $I^{*}g_{\pm}<\infty$ everywhere, 
\begin{equation*}
\norm{I^{*}g}_{C^{1,1}(\mR^{d})} \le \abs{\mS^{d-1}}M_{1}. 
\end{equation*} 
\end{lemma}

\begin{proof}
First, \eqref{eq:Borel-representative-I-adj} gives 
\begin{equation*}
\abs{(I^{*}g)(x)} \le \abs{\mS^{d-1}}\sup_{\xi^{\perp}}\abs{g(\cdot,\xi)} \quad \text{for all $x\in\mR^{d}$.}  
\end{equation*}
Since the map $x\mapsto g(P_{\xi}x,\xi)$ is $C^{1,1}$ with gradient $(\nabla_{\xi^{\perp}}g)(P_{\xi}x,\xi)$, \eqref{eq:Borel-representative-I-adj} and the dominated convergence theorem yield 
\begin{equation*}
\nabla (I^{*}g)(x) = \int_{\mS^{d-1}} (\nabla_{\xi^{\perp}}g)(P_{\xi}x,\xi)\,\rmd\sigma(\xi), 
\end{equation*}
and the stated bound. 
\end{proof}

\begin{lemma}\label{lem:continuous-potential}
Assume that\footnote{This holds under \eqref{eq:G1}.} $I^{*}g$ is defined everywhere, bounded and continuous on $\mR^{d}$. Then $U_{1}^{\mu_{*}}$ is continuous on $\mR^{d}$, 
\begin{equation*}
U_{1}^{\mu_{*}} \ge I^{*}g \text{ in $\mR^{d}$} ,\quad U_{1}^{\mu_{*}}=I^{*}g \text{ on $\supp\,(\mu_{*})$.} 
\end{equation*} 
Moreover, $\supp\,(\mu_{*})\subset\{I^{*}g>0\}$ and $\mu_{*}=0$ if and only if $I^{*}g\le0$ in $\mR^{d}$. 
\end{lemma}

\begin{proof}
Recall that $U_{1}^{\mu_{*}}$ is lower semi-continuous with values in $[0,\infty]$. 

\medskip 

\noindent\textbf{Step~1: mean-value formula.} 
Let $k(z):=\abs{z}^{1-d}$. For $x\in\mR^{d}$ and $r>0$, let
\begin{equation*}
P_{r}(x,y) := \hat{P}_{r}(y-x,0) \equiv \frac{\Gamma(\frac{d}{2})}{\pi^{\frac{d}{2}+1}}\,
\frac{r}{(\abs{y-x}^{2}-r^{2})^{\frac{1}{2}}\abs{y-x}^{d}}\,\chi_{\{\abs{y-x}>r\}}(x,y)
\end{equation*}
be the Poisson kernel of $(-\Delta)^{\frac12}$ for the ball $B_{r}(x)$, evaluated at its center, see \cite[(1.6.11')]{Landkof1972PotentialTheory} or \cite[(1.14)]{Buc16Green}. A direct computation in polar coordinates shows
\begin{equation*}
\int_{\mR^{d}} P_{r}(x,y)\,\rmd y = \frac{\Gamma(\frac{d}{2})}{\pi^{\frac{d}{2}+1}}\abs{\mS^{d-1}}r \int_{r}^{\infty}\frac{1}{\rho\sqrt{\rho^{2}-r^{2}}}\,\rmd\rho = \frac{\Gamma(\frac{d}{2})}{\pi^{\frac{d}{2}+1}}\cdot\frac{2\pi^{\frac{d}{2}}}{\Gamma(\frac{d}{2})}\cdot r\cdot\frac{\pi}{2r} = 1 
\end{equation*}
and $P_{r}(x,y)=r^{-d}P_{1}(0,(y-x)/r)$, so that
$P_{r}(x,\cdot)\,\rmd y\rightarrow\delta_{x}$ weakly as $r\searrow0$. 
For $z\in\mR^{d}$, set 
\begin{equation*}
K_{r}(z) := \int_{\mR^{d}}k(y-z)P_{r}(x,y)\,\rmd y. 
\end{equation*}
By \cite[(1.6.12')]{Landkof1972PotentialTheory}, we have 
\begin{subequations} 
\begin{equation}
K_{r}(z) = k(x-z) \quad \text{if $\abs{z-x}\ge r$.} \label{eq:convolution-kernel-1} 
\end{equation}
By \cite[Lemma~1.14]{Landkof1972PotentialTheory}, we have 
\begin{equation}
0 \le K_{r}(z) \le k(x-z) \quad \text{if $\abs{z-x}< r$.} \label{eq:convolution-kernel-2} 
\end{equation} 
\end{subequations} 
Everything is nonnegative, so Tonelli theorem gives 
\begin{equation*}
\int_{\mR^{d}}U_{1}^{\mu_{*}}(y)P_{r}(x,y)\,\rmd y = 2 \int_{\mR^{d}} \left( \int k(y-z)\,\rmd\mu_{*}(z)\right) P_{r}(x,y)\,\rmd y = 2 \int K_{r}(z)\,\rmd\mu_{*}(z). 
\end{equation*}
Hence, by \eqref{eq:convolution-kernel-1} and \eqref{eq:convolution-kernel-2}, we reach 
\begin{equation*}
\int_{\mR^{d}}U_{1}^{\mu_{*}}(y)P_{r}(x,y)\,\rmd y \le 2 \int k(x-z)\,\rmd\mu_{*}(z) = U_{1}^{\mu_{*}}(x) \quad \text{for all $r>0$ and $x\in\mR^{d}$.} 
\end{equation*}
and, for each $x\in\mR^{d}$, we have 
\begin{equation*}
K_{r}(z)\rightarrow k(x-z) \quad \text{as $r\searrow0$.} 
\end{equation*} 
\begin{itemize} 
\item If $U_{1}^{\mu_{*}}(x)<\infty$, then $k(x-\cdot)\in L^{1}(\mu_{*})$. By dominated convergence theorem, we have 
\begin{equation*}
\int_{\mR^{d}} U_{1}^{\mu_{*}}(y)P_{r}(x,y)\,\rmd y = 2 \int K_{r}(z)\,\rmd\mu_{*}(z) \rightarrow U_{1}^{\mu_{*}}(x) \quad \text{as $r\searrow0$.} 
\end{equation*} 
\item If $U_{1}^{\mu_{*}}(x)=\infty$, then Fatou's lemma yields 
\begin{equation*}
\liminf_{r\searrow0} \int_{\mR^{d}} U_{1}^{\mu_{*}}(y)P_{r}(x,y)\,\rmd y = \liminf_{r\searrow0} 2 \int K_{r}(z)\,\rmd\mu_{*}(z) \ge U_{1}^{\mu_{*}}(x) = \infty. 
\end{equation*}
\end{itemize} 
In either case, we conclude 
\begin{equation}
U_{1}^{\mu_{*}}(x) = \lim_{r\searrow0} \int_{\mR^{d}} U_{1}^{\mu_{*}}(y)P_{r}(x,y)\,\rmd y \quad \text{for all $x\in\mR^{d}$.} \label{eq:step1-conclusion}
\end{equation}

\medskip 

\noindent\textbf{Step~2: $U_{1}^{\mu_{*}}\ge I^{*}g$ everywhere.} 
Since $I^{*}g$ is defined at every point, by \eqref{eq:polar-set-Lebesgue-null} and \Cref{thm:EL} we have 
\begin{equation*}
U_{1}^{\mu_{*}} \ge I^{*}g \quad \text{a.e.,} 
\end{equation*}
so 
\begin{equation*}
\int_{\mR^{d}} U_{1}^{\mu_{*}}(y)P_{r}(x,y)\,\rmd y \ge \int_{\mR^{d}} (I^{*}g)(y)P_{r}(x,y)\,\rmd y \quad \text{for all $r>0$.} 
\end{equation*} 
Since $I^{*}g$ is bounded and continuous, \eqref{eq:step1-conclusion} and the fact $P_{r}(x,\cdot)\,\rmd y\rightarrow\delta_{x}$ weakly as $r\searrow0$ yields 
\begin{equation} 
\begin{aligned}
& U_{1}^{\mu_{*}}(x) = \lim_{r\searrow0} \int_{\mR^{d}} U_{1}^{\mu_{*}}(y)P_{r}(x,y)\,\rmd y \\
&\quad \ge \lim_{r\searrow0} \int_{\mR^{d}} (I^{*}g)(y)P_{r}(x,y)\,\rmd y = (I^{*}g)(x) \quad \text{for all $x\in\mR^{d}$.} 
\end{aligned} \label{eq:obstacle-condition}
\end{equation}

\medskip 

\noindent\textbf{Step~3: Continuity of $U_{1}^{\mu_{*}}$.} 
Let $x\in\supp\,(\mu_{*})$. Since $\mu_{*}(B_{1/n}(x))>0$ for all sufficiently large $n$, by \eqref{eq:contact-mu-ae} there exist $y_{n}\in B_{1/n}(x)$ with $U_{1}^{\mu_{*}}(y_{n})=(I^{*}g)(y_{n})$. Consequently, the lower semi-continuity of $U_{1}^{\mu_{*}}$ and the continuity of $I^{*}g$ gives 
\begin{equation*}
U_{1}^{\mu_{*}}(x) \le \liminf_{n\rightarrow\infty} U_{1}^{\mu_{*}}(y_{n}) = \lim_{n\rightarrow\infty} (I^{*}g)(y_{n}) = (I^{*}g)(x). 
\end{equation*}
Together with \eqref{eq:obstacle-condition}, we conclude 
\begin{equation}
U_{1}^{\mu_{*}}= I^{*}g \quad \text{on $\supp\,(\mu_{*})$.} \label{eq:identity-support}
\end{equation} 
Consequently, by \cite[Theorem~1.7]{Landkof1972PotentialTheory}, we conclude that $U_{1}^{\mu_{*}}$ is continuous in $\mR^{d}$. 

\medskip 

\noindent\textbf{Step~4: Support of $\mu_{*}$.} If $\mu_{*}\not\equiv0$, then $U_{1}^{\mu_{*}}>0$ everywhere since the kernel is positive, so by \eqref{eq:identity-support} we have 
\begin{equation*}
I^{*}g = U_{1}^{\mu_{*}} > 0 \quad \text{on $\supp\,(\mu_{*})$.} 
\end{equation*}
Conversely, if $\mu_{*}\equiv0$, then by \eqref{eq:obstacle-condition} we have 
\begin{equation*}
I^{*}g \le U_{1}^{\mu_{*}} = 0 \quad \text{in $\mR^{d}$.} 
\end{equation*}
This completes the proof of the lemma. 
\end{proof}

By \Cref{lem:continuous-potential}, $W:=U_{1}^{\mu_{*}}$ is a bounded continuous solution of the obstacle problem for the half Laplacian $(-\Delta)^{\frac{1}{2}}$ with obstacle $\varphi:=I^{*}g$: 
\begin{equation}
W\ge\varphi \text{ in $\mR^{d}$} ,\quad (-\Delta)^{\frac{1}{2}}W = \kappa_{d}\mu_{*}\ge0 \text{ in $\mathscr{D}'(\mR^{d})$} ,\quad (-\Delta)^{\frac{1}{2}}W=0 \text{ in $\{W>\varphi\}$.} \label{eq:obstacle-PDE} 
\end{equation}
Indeed, the last relation in \eqref{eq:obstacle-PDE} follows from $\supp\,(\mu_{*})\subset\{W=\varphi\}$. These are conditions \cite[(1.1)--(1.3)]{Silvestre2007} with $s=\frac{1}{2}$. The remaining condition \cite[(1.4)]{Silvestre2007} requires the decay assumption \eqref{eq:decay-Ig}. 

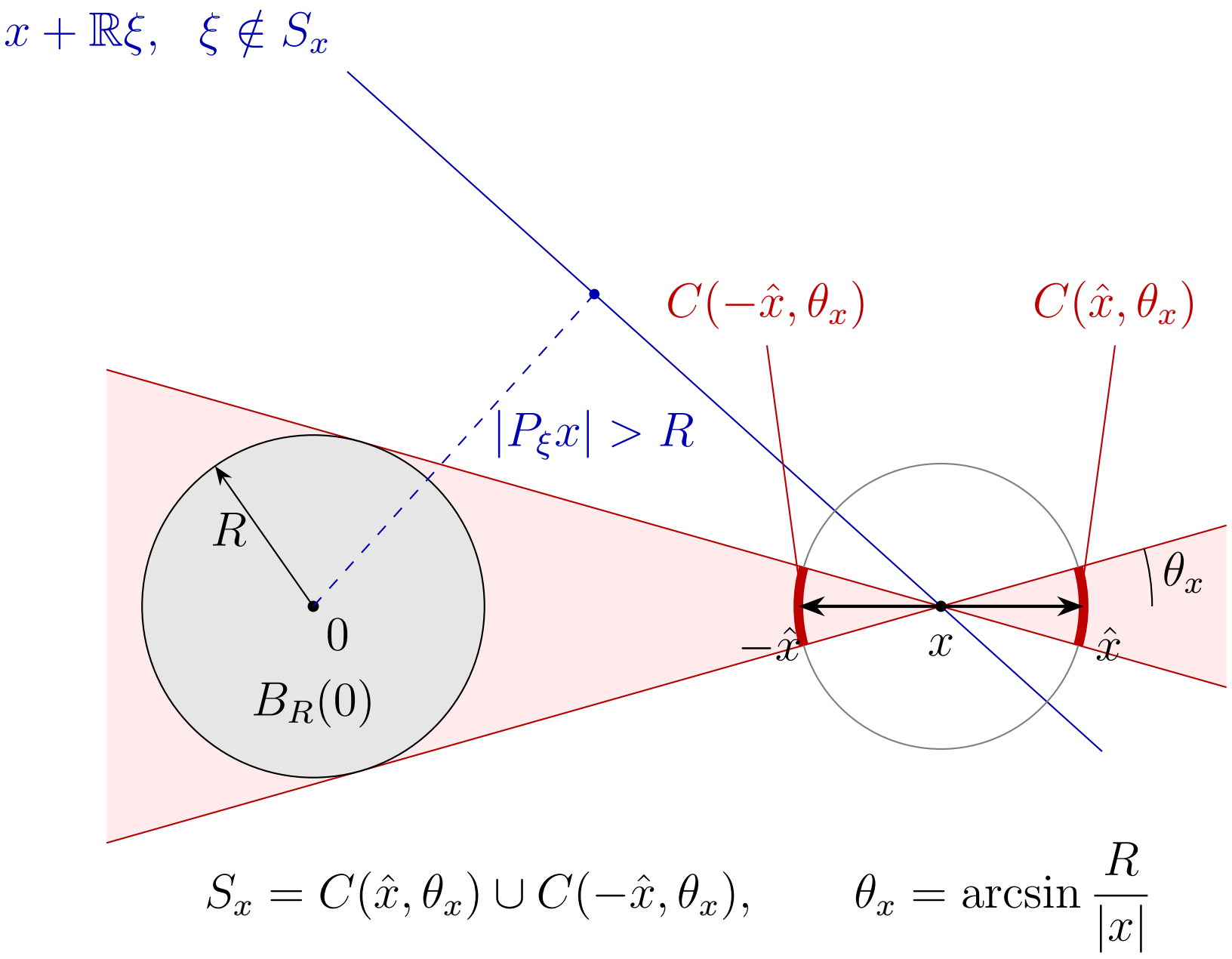
\begin{figure}
\begin{tikzpicture}[>=Stealth]
  \def\R{1.5}          
  \def\X{5.5}          
  \pgfmathsetmacro{\th}{asin(\R/\X)}   
  \def\rr{1.25}        
  \coordinate (O) at (0,0);
  \coordinate (x) at (\X,0);

  \fill[red!8] (x) -- ($(x)+(180-\th:7.6)$) -- ($(x)+(180+\th:7.6)$) -- cycle;
  \fill[red!8] (x) -- ($(x)+(-\th:2.6)$) -- ($(x)+(\th:2.6)$) -- cycle;
  \draw[red!70!black] ($(x)+(180-\th:7.6)$) -- ($(x)+(-\th:2.6)$);
  \draw[red!70!black] ($(x)+(180+\th:7.6)$) -- ($(x)+(\th:2.6)$);

  \fill[gray!20] (O) circle (\R);
  \draw (O) circle (\R);
  \fill (O) circle (1.4pt) node[below right=-1pt] {$0$};
  \draw[->] (O) -- node[left=-1pt,pos=0.55] {$R$} (125:\R);
  \node at (0,-0.85) {$B_R(0)$};

  \def\gam{42}
  \draw[blue!70!black] ($(x)+(180-\gam:7.0)$) -- ($(x)+(-\gam:1.9)$);
  \coordinate (F) at ($(x)!(O)!($(x)+(180-\gam:1)$)$);
  \draw[blue!70!black,dashed] (O) -- (F);
  \fill[blue!70!black] (F) circle (1.3pt);
  \node[blue!70!black,right=2pt] at ($(O)!0.55!(F)$) {$|P_\xi x|>R$};
  \node[blue!70!black,anchor=south east] at ($(x)+(180-\gam:7.0)$) {$x+\mathbb{R}\xi,\ \ \xi\notin S_x$};

  \draw[gray] (x) circle (\rr);
  \draw[red!75!black,line width=2.4pt] ($(x)+(180-\th:\rr)$) arc (180-\th:180+\th:\rr);
  \draw[red!75!black,line width=2.4pt] ($(x)+(-\th:\rr)$) arc (-\th:\th:\rr);
  \fill (x) circle (1.4pt) node[below=3pt] {$x$};
  \draw[->,thick] (x) -- ($(x)+(0:\rr)$);
  \draw[->,thick] (x) -- ($(x)+(180:\rr)$);
  \node[below=1pt] at ($(x)+(0:\rr)+(0.22,0)$) {$\hat x$};
  \node[below=1pt] at ($(x)+(180:\rr)+(-0.25,0)$) {$-\hat x$};

  \draw ($(x)+(0:1.85)$) arc (0:\th:1.85);
  \node at ($(x)+(\th/2:2.15)$) {$\theta_x$};

  \node[red!75!black] (cp) at ($(x)+(60:3.05)$) {$C(\hat x,\theta_x)$};
  \node[red!75!black] (cm) at ($(x)+(120:3.05)$) {$C(-\hat x,\theta_x)$};
  \draw[red!75!black,thin] (cp.south) -- ($(x)+(8:\rr)$);
  \draw[red!75!black,thin] (cm.south) -- ($(x)+(172:\rr)$);

  \node[align=center] at (3.2,-2.55)
    {$S_x=C(\hat x,\theta_x)\cup C(-\hat x,\theta_x),
      \qquad \theta_x=\arcsin\dfrac{R}{|x|}$};
\end{tikzpicture}
\caption{Schematic illustration of the set $S_x$ defined in \eqref{eq:Sx}. The figure was generated with the assistance of Claude Opus~5.5.} 
    \label{fig:Sx}
\end{figure}

\begin{lemma}\label{lem:decay}
Assume that the hypotheses of \Cref{lem:continuous-potential} hold. If, in addition, 
\begin{equation*}
\sup_{\xi^{\perp}}\abs{g(\cdot,\xi)} \le M' 
\end{equation*}
for some $M'>0$, and the decay condition \eqref{eq:decay-Ig} is satisfied, then 
\begin{equation*}
\varphi(x) \rightarrow 0 \quad\text{and}\quad W(x)\rightarrow0 \quad\text{as $\abs{x}\rightarrow\infty$.} 
\end{equation*} 
\end{lemma}

\begin{proof} 
Let $\epsilon>0$, and choose $R>0$ such that $\abs{g(y,\xi)}\le\epsilon$ for $\abs{y}\ge R$ and $\sigma$-a.e. $\xi$. 

Since $\abs{P_{\xi}x}^{2}=\abs{x}^{2}-(x\cdot\xi)^{2}=\abs{x}^{2}\sin^{2}\angle(x,\xi)$, for $\abs{x}>R$ the set 
\begin{equation}
S_{x}:=\left\{\xi\in\mS^{d-1}:\abs{P_{\xi}x}<R\right\} \label{eq:Sx}
\end{equation} 
is the union of the two antipodal spherical caps of angular radius
\begin{equation*}
\theta_{x}:=\arcsin(R/\abs{x})\le\frac{\pi R}{2\abs{x}} 
\end{equation*}
centered at $\pm x/|x|$, see \Cref{fig:Sx}, so that 
\begin{equation*}
\sigma(S_{x})\le\frac{2\abs{\mathbb{S}^{d-2}}}{d-1}\theta_{x}^{d-1}\rightarrow 0 \quad \text{as $\abs{x}\rightarrow\infty$.} 
\end{equation*}
Hence, by \eqref{eq:Borel-representative-I-adj} we see that 
\begin{equation*}
\begin{aligned}
\abs{\varphi(x)} &\le \int_{S_{x}} \abs{g(P_{\xi}x,\xi)}\,\rmd\sigma(\xi) + \int_{\mS^{d-1}\setminus S_{x}} \abs{g(P_{\xi}x,\xi)}\,\rmd\sigma(\xi) \\ 
&\le \sigma(S_{x}) \sup_{\xi^{\perp}}\abs{g(\cdot,\xi)} + \abs{\mS^{d-1}}\epsilon. 
\end{aligned}
\end{equation*} 
By arbitrariness of $\epsilon>0$, we conclude $\varphi(x)\rightarrow0$ as $\abs{x}\rightarrow\infty$. 

For the second part, we write 
\begin{equation*}
W = U_{1}^{\mu_{*}|_{B_{R}}} + U_{1}^{\mu_{*}|_{\mR^{d}\setminus B_{R}}} \quad \text{in $\mR^{d}$.} 
\end{equation*}
By \Cref{lem:continuous-potential}, we have 
\begin{equation*}
U_{1}^{\mu_{*}|_{\mR^{d}\setminus B_{R}}} \le W=\varphi \le \sup_{\abs{y}\ge R}\varphi_{+}(y) \quad \text{$\mu_{*}|_{\mR^{d}\setminus B_{R}}$-a.e.,} 
\end{equation*}
hence, by the first maximum principle of potential theory \cite[Theorem~1.10]{Landkof1972PotentialTheory}, we reach 
\begin{equation*}
U_{1}^{\mu_{*}|_{\mR^{d}\setminus B_{R}}} \le \sup_{\abs{y}\ge R}\varphi_{+}(y) \quad \text{in $\mR^{d}$.} 
\end{equation*}
Since $\lim_{\abs{x}\rightarrow\infty}U_{1}^{\mu_{*}|_{B_{R}}}=0$,  
\begin{equation*}
\limsup_{\abs{x}\rightarrow\infty} W(x) \le \sup_{\abs{y}\ge R}\varphi_{+}(y), 
\end{equation*}
which tends to $0$ as $R\rightarrow\infty$. 
\end{proof}

We now show that the unique minimizer $\mu_{*}$ admits a continuous representative. 

\begin{lemma}\label{lem:representative-minimizer} 
Assume \eqref{eq:G1} and \eqref{eq:decay-Ig}. Then $W\in C_{\rm loc}^{1,\alpha}(\mR^{d})$ for all $0<\alpha<\frac{1}{2}$, and $\mu_{*}=f_{*}\,\rmd x$ with 
\begin{equation*}
f_{*}:=\kappa_{d}^{-1}(-\Delta)^{\frac{1}{2}}W \in L^{\infty}(\mR^{d})\cap \bigcap_{0<\alpha<\frac{1}{2}}C_{\rm loc}^{0,\alpha}(\mR^{d}). 
\end{equation*}
In particular, $f_{*}\ge0$ in $\mR^{d}$ and $f_{*}=0$ in $\{W>\varphi\}$. 
\end{lemma}

\begin{proof}
By \Cref{lem:C11-obstacle,lem:continuous-potential,lem:decay}, $W$ is a continuous solution of the obstacle problem \cite[(1.1)--(1.4)]{Silvestre2007} with $s=\frac{1}{2}$ and obstacle $\varphi\in C^{1,1}(\mR^{d})\cap L^{\infty}(\mR^{d})$. The proof of \cite[Proposition~3.6]{Silvestre2007} uses only the continuity of the solution and \cite[(1.1)--(1.4)]{Silvestre2007}, hence $W$ is the least supersolution of $(-\Delta)^{\frac{1}{2}}$ lying above the obstacle $\varphi$ and non-negative at infinity. In particular, the solution of \cite[(1.1)--(1.4)]{Silvestre2007} is unique. Therefore, \cite[Theorem~5.8]{Silvestre2007} yields 
\begin{equation*}
W\in \bigcap_{0<\alpha<\frac{1}{2}}C_{\rm loc}^{1,\alpha}(\mR^{d}). 
\end{equation*}
Next, \cite[Proposition~5.7]{Silvestre2007}, applied to $W-\varphi$ as in the proof of \cite[Theorem~5.8]{Silvestre2007}, gives 
\begin{equation*}
(-\Delta)^{\frac{1}{2}}(W-\varphi) \in \bigcap_{0<\alpha<\frac{1}{2}}C_{\rm loc}^{0,\alpha}(\mR^{d}). 
\end{equation*}
\eqref{eq:G1} and \cite[Proposition~2.6]{Silvestre2007} give 
\begin{equation*}
(-\Delta)^{\frac{1}{2}}\varphi\in L^{\infty}(\mR^{d}) \cap \bigcap_{0<\alpha'<1}C_{\rm loc}^{0,\alpha'}(\mR^{d}). 
\end{equation*}
By \cite[Proposition~3.12]{Silvestre2007}, we know that 
\begin{equation*}
(-\Delta)^{\frac{1}{2}}W\in L^{\infty}(\mR^{d}) \cap \bigcap_{0<\alpha<\frac{1}{2}}C_{\rm loc}^{0,\alpha}(\mR^{d}). 
\end{equation*}
By \cite[Proposition~2.4]{Silvestre2007}, we have 
\begin{equation}
\left((-\Delta)^{\frac{1}{2}}W\right)(x) = \frac{\Gamma(\frac{d+1}{2})}{2\pi^{\frac{d+1}{2}}}\int_{\mR^{d}}\frac{2W(x)-W(x+y)-W(x-y)}{\abs{y}^{d+1}}\,\rmd y, \label{eq:singular-integral}
\end{equation}
and 
\begin{equation}
\left((-\Delta)^{\frac{1}{2}}\varphi\right)(x) = \frac{\Gamma(\frac{d+1}{2})}{2\pi^{\frac{d+1}{2}}}\int_{\mR^{d}}\frac{2\varphi(x)-\varphi(x+y)-\varphi(x-y)}{\abs{y}^{d+1}}\,\rmd y, \label{eq:singular-integral-varphi}
\end{equation}
where the integrals converge absolutely. In particular, $(-\Delta)^{\frac{1}{2}}W=\kappa_{d}\mu_{*}$. Thus $\mu_{*}=f_{*}\,\rmd x$ and the remaining assertions follow from $\mu_{*}\ge0$ and \eqref{eq:obstacle-PDE}. 
\end{proof}

By using \eqref{eq:singular-integral}, we can obtain an envelope bound for $f_{*}$. 

\begin{lemma}\label{lem:envelope-bound}
Assume \eqref{eq:G1} and \eqref{eq:decay-Ig}. Then 
\begin{equation*}
0 \le f_{*}(x) \le \kappa_{d}^{-1}\left( (-\Delta)^{\frac{1}{2}}\varphi \right)_{+}(x) \chi_{\{\varphi>0\}}(x) \quad \text{for all $x\in\mR^{d}$.} 
\end{equation*}
\end{lemma}

\begin{proof}
Since $W\ge\varphi$ in $\mR^{d}$ (cf. \eqref{eq:obstacle-PDE}), we divide the proof into two cases. 

\medskip 

\noindent\textbf{Case~1.} If $W(x)>\varphi(x)$, then by the last assertion in \Cref{lem:representative-minimizer}, we know that $f_{*}(x)=0$. 

\medskip 

\noindent\textbf{Case~2.} If $W(x)=\varphi(x)$, then by $W\ge\varphi$ in $\mR^{d}$, we have 
\begin{equation*}
2W(x)-W(x+y)-W(x-y) \le 2\varphi(x) - \varphi(x+y) - \varphi(x-y) \quad\text{for all $y\in\mR^{d}$.} 
\end{equation*}
By \eqref{eq:singular-integral} and \eqref{eq:singular-integral-varphi}, we have 
\begin{equation*}
\kappa_{d}f_{*}(x) = \left((-\Delta)^{\frac{1}{2}}W\right)(x) \le \left((-\Delta)^{\frac{1}{2}}\varphi\right)(x) \le \left((-\Delta)^{\frac{1}{2}}\varphi\right)_{+}(x). 
\end{equation*}
Finally, if $\varphi(x)\le0$, then by the last assertion in \Cref{lem:continuous-potential}, we know that $x\notin\supp\,(\mu_{*})$, so $f_{*}(x)=0$ by continuity of $f_{*}$. 
\end{proof}

Using the slice identity established in \Cref{appen:slice-theorem}, which generalizes \cite[Chapter~VII, (2.8)]{Natterer2001}, we derive an $L^{2}$ estimate for the classical filtered backprojection $(-\Delta)^{\frac{1}{2}}\varphi$. 

\begin{lemma}\label{lem:backprojection}
Assume \eqref{eq:g-H-half}. Then $\mF[(-\Delta)_{F}^{\frac{1}{2}}\varphi](\eta):=\abs{\eta}\hat{\varphi}(\eta)$ is well-defined and satisfies 
\begin{equation*}
\norm{(-\Delta)_{F}^{\frac{1}{2}}\varphi}_{L^{2}(\mR^{d})} \le (2\pi\abs{\mS^{d-2}})^{\frac{1}{2}}\norm{g}_{\dot{H}_{y}^{1/2}}. 
\end{equation*}
\end{lemma}

\begin{proof}
For each $\eta\in\mR^{d}\setminus\{0\}$, we write $\mS_{\eta}:=\mS^{d-1}\cap\eta^{\perp}$ and $\sigma_{d-2}^{\eta}$ for its surface measure. 
Let 
\begin{equation*}
G(\eta) := \int_{\mS_{\eta}}\hat{g}(\eta,\xi)\,\rmd\sigma_{d-2}^{\eta}(\xi). 
\end{equation*}
First, we see that 
\begin{equation}
\abs{G(\eta)}^{2} \le \abs{\mS^{d-2}} \int_{\mS_{\eta}} \abs{\hat{g}(\eta,\xi)}^{2}\,\rmd\sigma_{d-2}^{\eta}(\xi). \label{eq:G-CS}
\end{equation}
Multiplying \eqref{eq:G-CS} by $\abs{\eta}^{-1}$, integrate over $\mR^{d}$, and apply \Cref{lem:flag-identity} with $F=\abs{\hat{g}}^{2}$, we see that 
\begin{equation*}
\begin{aligned}
\int_{\mR^{d}}\frac{\abs{G(\eta)}^{2}}{\abs{\eta}}\,\rmd\eta &\le \abs{\mS^{d-2}} \int_{\mR^{d}} \frac{1}{\abs{\eta}} \left(\int_{\mS_{\eta}} \abs{\hat{g}(\eta,\xi)}^{2}\,\rmd\sigma_{d-2}^{\eta}(\xi)\right)\,\rmd\eta \\ 
&= \abs{\mS^{d-2}}\int_{\mS^{d-1}}\int_{\xi^{\perp}}\abs{\hat{g}(\eta,\xi)}^{2}\,\rmd\eta\,\rmd\sigma = \abs{\mS^{d-2}}\norm{g}_{L^{2}(T\mS^{d-1})}^{2}. 
\end{aligned}
\end{equation*}
Consequently, we have 
\begin{equation} 
\begin{aligned} 
&\int_{B_{1}}\frac{\abs{G(\eta)}}{\abs{\eta}}\,\rmd\eta \le \left( \int_{B_{1}}\frac{\abs{G(\eta)}^{2}}{\abs{\eta}}\,\rmd\eta \right)^{1/2} \left( \int_{B_{1}}\frac{1}{\abs{\eta}}\,\rmd\eta \right)^{1/2} \\
&\quad \le \frac{\abs{\mS^{d-1}}^{1/2}\abs{\mS^{d-2}}^{1/2}\norm{g}_{L^{2}(T\mS^{d-1})}}{(d-1)^{1/2}} 
\end{aligned} \label{eq:G-loc-L1}
\end{equation}
On the other hand, integrating \eqref{eq:G-CS} without the weight $\abs{\eta}^{-1}$, similar computations yield 
\begin{equation}
\begin{aligned}
\int_{\mR^{d}}\abs{G(\eta)}^{2}\,\rmd\eta &\le \abs{\mS^{d-2}} \int_{\mR^{d}} \left(\int_{\mS_{\eta}} \abs{\hat{g}(\eta,\xi)}^{2}\,\rmd\sigma_{d-2}^{\eta}(\xi)\right)\,\rmd\eta \\ 
&= \abs{\mS^{d-2}}\int_{\mS^{d-1}}\int_{\xi^{\perp}}\abs{\eta}\abs{\hat{g}(\eta,\xi)}^{2}\,\rmd\eta\,\rmd\sigma = \abs{\mS^{d-2}}\norm{g}_{\dot{H}_{y}^{1/2}}^{2} \overset{\eqref{eq:g-H-half}}{<} \infty. 
\end{aligned} \label{eq:G-L2-estimate}
\end{equation}
Hence, by \eqref{eq:G-loc-L1} and \eqref{eq:G-L2-estimate}, we have 
\begin{equation*}
\eta\mapsto\frac{G(\eta)}{\abs{\eta}} = \frac{G(\eta)}{\abs{\eta}}\chi_{B_{1}}(\eta) + \frac{G(\eta)}{\abs{\eta}}\chi_{\mR^{d}\setminus B_{1}}(\eta) \in L^{1}(B_{1}) + L^{2}(\mR^{d}\setminus B_{1}), 
\end{equation*}
and it is a tempered distribution. 

Let $f\in\calS(\mR^{d})$. The Plancherel theorem on each $\xi^{\perp}$, the Fourier slice theorem \cite[Chapter~II, Theorem~1.1]{Natterer2001} 
\begin{equation*} 
(If)\ehat(\eta,\xi)=(2\pi)^{1/2}\hat{f}(\eta) 
\end{equation*} 
and \Cref{lem:flag-identity} give 
\begin{equation}
(\varphi,f)_{L^{2}(\mR^{d})} = (g,If)_{L^{2}(T\mS^{d-1})} = (2\pi)^{\frac{1}{2}}\int_{\mR^{d}}\frac{G(\eta)}{\abs{\eta}}\overline{\hat{f}(\eta)}\,\rmd\eta, \label{eq:slice-half-Laplacian}
\end{equation}
therefore, 
\begin{equation}
\hat{\varphi}(\eta) = (2\pi)^{\frac{1}{2}}\frac{G(\eta)}{\abs{\eta}} \quad \text{for a.e. $\eta\in\mR^{d}$.} \label{eq:Fourier-representation} 
\end{equation}
Finally, our result follows from \eqref{eq:G-L2-estimate} and \eqref{eq:Fourier-representation}. 
\end{proof} 

We emphasize that two notions of the half-Laplacian are involved. In \Cref{lem:representative-minimizer}, $(-\Delta)^{\frac{1}{2}}\varphi$ is understood in the pointwise integral sense given by \eqref{eq:singular-integral-varphi}, which requires assumption \eqref{eq:G1}. In contrast, in \Cref{lem:backprojection}, $(-\Delta)_{F}^{\frac{1}{2}}\varphi$ is defined as a Fourier multiplier and requires only assumption \eqref{eq:g-H-half}. To combine the two lemmas, we check that they define the same function. 

\begin{lemma}\label{lem:coincide}
Assume \eqref{eq:g-H-half} and \eqref{eq:G1}. Then 
\begin{equation*}
(-\Delta)^{\frac{1}{2}}\varphi = (-\Delta)_{F}^{\frac{1}{2}}\varphi \quad \text{a.e. in $\mR^{d}$.} 
\end{equation*} 
In particular, $(-\Delta)^{\frac{1}{2}}\varphi\in L^{2}(\mR^{d})$. 
\end{lemma}

\begin{proof} 
By \Cref{lem:C11-obstacle}, which uses \eqref{eq:G1}, $\varphi\in C^{1,1}(\mR^{d})\cap L^{\infty}(\mR^{d})$. Hence \cite[Definition~2.3 and Proposition~2.4]{Silvestre2007}, applied with $s=\frac{1}{2}$ and $\Omega=\mR^{d}$, shows that the distribution $(-\Delta)^{\frac{1}{2}}\varphi$ has a continuous representative, and 
\begin{equation} 
\int_{\mR^{d}} ((-\Delta)^{\frac{1}{2}}\varphi)(x)\psi(x)\,\rmd x = \int_{\mR^{d}}\varphi(x)f(x)\,\rmd x ,\quad f:=(-\Delta)^{\frac{1}{2}}\psi\in\overline{\calS}_{1/2}, \label{eq:choice-f} 
\end{equation} 
for every real-valued $\psi\in C_{c}^{\infty}(\mR^{d})$. By the definition of $\overline{\calS}_{1/2}$, we have 
\begin{equation}
\abs{f(x)} \le C(1+\abs{x})^{-d-1} \quad \text{for all $x\in\mR^{d}$.} \label{eq:f-pointwise-estimate-L1}
\end{equation} 
However, in general, $f$ does not belong to $\calS(\mR^{d})$, so we cannot directly apply \eqref{eq:slice-half-Laplacian}. We verify it for this $f$. 

By \cite[(2.1)]{Silvestre2007}, $\hat{f}(\eta)=\abs{\eta}\hat{\psi}(\eta)$. Since $\abs{g}\le M_{1}$ by \eqref{eq:G1} and $f\in L^{1}(\mR^{d})$ by \eqref{eq:f-pointwise-estimate-L1}, Fubini's theorem gives 
\begin{equation*} 
(\varphi,f)_{L^{2}(\mR^{d})} = (g,If)_{L^{2}(T\mS^{d-1})}. 
\end{equation*} 
For every $\xi$, $(If)(\cdot,\xi)\in L^{1}(\xi^{\perp})$ has Fourier transform $(2\pi)^{\frac{1}{2}}\abs{\eta}\hat{\psi}(\eta)$, which belongs to $L^{2}(\xi^{\perp})$. Moreover, by the Cauchy-Schwartz inequality and \Cref{lem:flag-identity}, 
\begin{equation*}
\int_{\mS^{d-1}}\int_{\xi^{\perp}}\abs{\hat{g}(\eta,\xi)}\abs{\eta}\abs{\hat{\psi}(\eta)}\,\rmd\eta\,\rmd\sigma(\xi) \le \abs{\mS^{d-2}}^{\frac{1}{2}}\norm{g}_{\dot{H}_{y}^{1/2}}\norm{\psi}_{L^{2}(\mR^{d})} < \infty. 
\end{equation*}
Hence the Plancherel theorem on each $\xi^{\perp}$, \Cref{lem:flag-identity} and Parseval's identity give 
\begin{equation*}
(\varphi,f)_{L^{2}(\mR^{d})} = (2\pi)^{\frac{1}{2}}\int_{\mR^{d}}G(\eta)\overline{\hat{\psi}(\eta)}\,\rmd\eta = \int_{\mR^{d}} ((-\Delta)_{F}^{\frac{1}{2}}\varphi)(x)\psi(x)\,\rmd x. 
\end{equation*}
Combining this with \eqref{eq:choice-f}, we get 
\begin{equation*}
\int_{\mR^{d}} \left( (-\Delta)^{\frac{1}{2}}\varphi - (-\Delta)_{F}^{\frac{1}{2}}\varphi \right)(x)\psi(x)\,\rmd x=0.  
\end{equation*}
Since $(-\Delta)^{\frac{1}{2}}\varphi,(-\Delta)_{F}^{\frac{1}{2}}\varphi\in L_{\rm loc}^{1}(\mR^{d})$, by arbitrariness of real-valued $\psi\in C_{c}^{\infty}(\mR^{d})$, we conclude our lemma. 
\end{proof} 

With \Cref{thm:well-posedness,lem:continuous-potential,lem:representative-minimizer,lem:envelope-bound,lem:backprojection,lem:coincide} at hand, we are now ready to prove \Cref{thm:regularity}. 

\begin{proof}[Proof of \Cref{thm:regularity}]
By \Cref{thm:well-posedness,lem:representative-minimizer}, $\mu_{*}=f_{*}\,\rmd x$ with 
\begin{equation*}
f_{*} \in L^{\infty}(\mR^{d})\cap \bigcap_{0<\alpha<\frac{1}{2}}C_{\rm loc}^{0,\alpha}(\mR^{d}). 
\end{equation*}
The point-wise bound is \Cref{lem:envelope-bound}. For $L^{2}$ bound, \Cref{lem:envelope-bound} gives 
\begin{equation*}
0 \le f_{*}(x) \le \kappa_{d}^{-1}\abs{(-\Delta)^{\frac{1}{2}}\varphi(x)}=\kappa_{d}^{-1}\abs{(-\Delta)^{\frac{1}{2}}(I^{*}g)(x)} \quad \text{for all $x\in\mR^{d}$.} 
\end{equation*}
Squaring, integrating, and using \Cref{lem:coincide} and then \Cref{lem:backprojection}, we obtain 
\begin{equation*}
\norm{f_{*}}_{L^{2}(\mR^{d})} \le \kappa_{d}^{-1}\norm{(-\Delta)^{\frac{1}{2}}\varphi}_{L^{2}(\mR^{d})} = \kappa_{d}^{-1}\norm{(-\Delta)_{F}^{\frac{1}{2}}\varphi}_{L^{2}(\mR^{d})} \le \kappa_{d}^{-1}(2\pi\abs{\mS^{d-2}})^{\frac{1}{2}}\norm{g}_{\dot{H}_{y}^{1/2}}. 
\end{equation*} 
Uniqueness over $\{f\in L^2(\mathbb R^d):f\ge0\}\cap\mE^{+}$ is inherited from \Cref{thm:well-posedness}, since this set is contained in $\mathfrak E^+$.
Finally, the complementarity relations follow from \Cref{thm:well-posedness,lem:representative-minimizer,lem:continuous-potential}. 
\end{proof}

\appendix 
\crefalias{section}{appendix}
\section{A useful slice identity\label{appen:slice-theorem}}   

Recall that, for each $\eta\in\mR^{d}\setminus\{0\}$, we write $\mS_{\eta}:=\mS^{d-1}\cap\eta^{\perp}$ and $\sigma_{d-2}^{\eta}$ for its surface measure. We establish a useful identity. 

\begin{lemma}\label{lem:flag-identity} 
For every Borel function $F\ge0$ on $T\mS^{d-1}$, 
\begin{equation*}
\int_{\mS^{d-1}}\int_{\xi^{\perp}}F(\eta,\xi)\,\rmd\eta\,\rmd\sigma(\xi) = \int_{\mR^{d}}\frac{1}{\abs{\eta}}\int_{\mS_{\eta}}F(\eta,\xi)\,\rmd\sigma_{d-2}^{\eta}(\xi)\,\rmd\eta. 
\end{equation*} 
\end{lemma}

\begin{proof} 
Both sides of the identity, viewed as functionals of $F$, are positive linear functionals on $C_{c}(T\mS^{d-1})$, hence they are given by Radon measures on $T\mS^{d-1}$. By the uniqueness part of the Riesz representation theorem, it suffices to prove the identity for $F\in C_{c}(T\mS^{d-1})$. 

Given a nonnegative $F\in C_{c}(T\mS^{d-1})$, fix a cutoff function $\Xi\in C_{c}(\mR)$ with $0\le\Xi\le1$ and $\Xi(0)=1$, and put 
\begin{equation*}
G(\eta,\xi) := F(\eta-(\eta\cdot\xi)\xi,\xi)\Xi(\eta\cdot\xi) \quad\text{for all $(\eta,\xi)\in\mR^{d}\times\mS^{d-1}$.}  
\end{equation*}
Then $G\in C_{c}(\mR^{d}\times\mS^{d-1})$ and $G|_{T\mS^{d-1}}=F$. Choose $R>0$ such that $G(\eta,\xi)=0$ whenever $\abs{\eta}\ge R$. For $\varepsilon>0$, let 
\begin{equation*}
J_{\varepsilon} := \frac{1}{2\varepsilon}\int_{\mS^{d-1}}\int_{\mR^{d}} G(\eta,\xi) \chi_{\{\abs{\eta\cdot\xi}<\varepsilon\}}(\eta,\xi)\,\rmd\eta\,\rmd\sigma(\xi). 
\end{equation*}
The integrand is bounded and has compact support, so we may compute $J_{\varepsilon}$ in both orders by Fubini's theorem. 

\medskip 

\noindent\textbf{Step~1 (Integrating first in $\eta$).} 
We first show that $J_{\varepsilon}$ converges to the left-hand side. For fixed $\xi$, we write $\eta=\eta'+t\xi$ with $\eta'\in\xi^{\perp}$ and $t\in\mR$. By uniform continuity of $G$, we have 
\begin{equation*}
\begin{aligned}
& \frac{1}{2\varepsilon}\int_{\mR^{d}} G(\eta,\xi) \chi_{\{\abs{\eta\cdot\xi}<\varepsilon\}}(\eta,\xi)\,\rmd\eta = \frac{1}{2\varepsilon}\int_{-\varepsilon}^{\varepsilon}\int_{\xi^{\perp}}G(\eta'+t\xi,\xi)\,\rmd\eta'\,\rmd t \\
&\quad \rightarrow \int_{\xi^{\perp}}G(\eta',\xi)\,\rmd\eta' = \int_{\xi^{\perp}}F(\eta,\xi)\,\rmd\eta \quad \text{as $\varepsilon\searrow0$.} 
\end{aligned} 
\end{equation*}
Note that 
\begin{equation*}
\left| \frac{1}{2\varepsilon}\int_{-\varepsilon}^{\varepsilon}\int_{\xi^{\perp}}G(\eta'+t\xi,\xi)\,\rmd\eta'\,\rmd t \right| \le \norm{G}_{L^{\infty}(\mR^{d}\times\mS^{d-1})}\abs{B_{R}^{d-1}}, 
\end{equation*}
where $B_{R}^{d-1}$ is a ball of radius $R$ in $\mR^{d-1}$. 
Therefore, by dominated convergence theorem we conclude that 
\begin{equation}
J_{\varepsilon} \rightarrow \int_{\mS^{d-1}}\int_{\xi^{\perp}}F(\eta,\xi)\,\rmd\eta\,\rmd\sigma(\xi) \quad \text{as $\varepsilon\searrow0$.} \label{eq:integrating-first-xi}
\end{equation}

\medskip 

\begin{figure}
\begin{tikzpicture}[>=Stealth,scale=1]
\def\R{3}\def\t{0.32}\def\s{0.55}\def\ph{-66}\def\d{0.13}
\pgfmathsetmacro{\c}{sqrt(1-\s*\s)}
\pgfmathsetmacro{\cd}{sqrt(1-\d*\d)}
\fill[orange!18]
  (\R*\cd,\d*\R) arc[start angle=0,end angle=-180,x radius=\R*\cd,y radius=\t*\R*\cd]
  -- (-\R*\cd,-\d*\R) arc[start angle=180,end angle=360,x radius=\R*\cd,y radius=\t*\R*\cd] -- cycle;
\draw[thick] (0,0) circle (\R);
\draw[blue!70!black,thick] (\R,0) arc[start angle=0,end angle=-180,x radius=\R,y radius=\t*\R];
\draw[blue!70!black,thick,dashed] (\R,0) arc[start angle=0,end angle=180,x radius=\R,y radius=\t*\R];
\foreach \z in {\d,-\d}{
 \draw[orange!80!black,thin] (\R*\cd,\z*\R) arc[start angle=0,end angle=-180,x radius=\R*\cd,y radius=\t*\R*\cd];
 \draw[orange!80!black,thin,dashed] (\R*\cd,\z*\R) arc[start angle=0,end angle=180,x radius=\R*\cd,y radius=\t*\R*\cd];}
\draw[red!70!black] (\R*\c,\s*\R) arc[start angle=0,end angle=-180,x radius=\R*\c,y radius=\t*\R*\c];
\draw[red!70!black,dashed] (\R*\c,\s*\R) arc[start angle=0,end angle=180,x radius=\R*\c,y radius=\t*\R*\c];

\pgfmathsetmacro{\th}{acos(\s)}\def\dth{14}\def\dph{30}
\pgfmathsetmacro{\thb}{\th+\dth}\pgfmathsetmacro{\phb}{\ph+\dph}
\pgfmathsetmacro{\cb}{sin(\thb)}\pgfmathsetmacro{\sb}{cos(\thb)}
\draw[red!70!black,densely dotted] (\R*\cb,\sb*\R) arc[start angle=0,end angle=-180,x radius=\R*\cb,y radius=\t*\R*\cb];
\fill[red!45,opacity=0.8]
  plot[domain=\ph:\phb,samples=20] ({\R*sin(\th)*cos(\x)},{\R*cos(\th)+\t*\R*sin(\th)*sin(\x)})
  -- plot[domain=\th:\thb,samples=10] ({\R*sin(\x)*cos(\phb)},{\R*cos(\x)+\t*\R*sin(\x)*sin(\phb)})
  -- plot[domain=\phb:\ph,samples=20] ({\R*sin(\thb)*cos(\x)},{\R*cos(\thb)+\t*\R*sin(\thb)*sin(\x)})
  -- plot[domain=\thb:\th,samples=10] ({\R*sin(\x)*cos(\ph)},{\R*cos(\x)+\t*\R*sin(\x)*sin(\ph)}) -- cycle;
\draw[gray!70!black,thin] plot[domain=0:180,samples=60] ({\R*sin(\x)*cos(\ph)},{\R*cos(\x)+\t*\R*sin(\x)*sin(\ph)});
\node[gray!50!black,font=\scriptsize,anchor=west] at ({\R*sin(140)*cos(\ph)+0.05},{\R*cos(140)+\t*\R*sin(140)*sin(\ph)}) {meridian through $\xi$};
\coordinate (Pm) at ({\R*sin(\th+\dth/2)*cos(\ph)},{\R*cos(\th+\dth/2)+\t*\R*sin(\th+\dth/2)*sin(\ph)});
\node[font=\small,anchor=west,inner sep=1pt] at ($(Pm)+(0.04,0)$) {$\mathrm{d}\theta$};
\coordinate (Pl) at ({\R*sin(\th)*cos(\ph+\dph/2)},{\R*cos(\th)+\t*\R*sin(\th)*sin(\ph+\dph/2)});
\draw[dashed,gray] (0,-\R) -- (0,0);
\draw[->,thick] (0,0) -- (0,\R) node[above] {$\hat\eta$};
\fill (0,-\R) circle (1.3pt) node[below] {$-\hat\eta$};
\coordinate (O) at (0,0);
\coordinate (S) at (0,\s*\R);
\coordinate (W) at ({\R*cos(\ph)},{\t*\R*sin(\ph)});
\coordinate (X) at ({\R*\c*cos(\ph)},{\s*\R+\t*\R*\c*sin(\ph)});
\draw[->,thick,blue!70!black] (O) -- (W);
\draw[->,thick,red!70!black] (S) -- (X) node[pos=0.35,above right=1pt,font=\small,fill=white,fill opacity=0.85,text opacity=1,inner sep=1pt] {$\sqrt{1-s^{2}}\,\omega$};
\draw[->,thick] (O) -- (X);
\draw[thick] (S) -- ++(-0.12,0);
\node[left,font=\small] at (S) {$s\hat\eta$};
\fill (O) circle (1.3pt) node[left] {$0$};
\fill[red!70!black] (X) circle (1.8pt) ;
\fill[blue!70!black] (W) circle (1.8pt) node[below right] {$\omega\in\mathbb{S}_\eta$};
\draw[thin,red!70!black] (X) -- (\R+0.25,\R*0.78) node[right,font=\small,inner sep=1pt] {$\xi=s\hat\eta+\sqrt{1-s^{2}}\,\omega$};
\draw ([shift={(90:0.75)}]O) arc[start angle=90,end angle=46,radius=0.75];
\node[font=\small] at (70:0.52) {$\theta$};
\node[blue!70!black,font=\small,align=left] at (\R+1.85,-0.1) {equator $\mathbb{S}_\eta$\\ ($s=0$, i.e.\ $\eta\cdot\xi=0$)};
\node[red!70!black,font=\small,align=right] at (-\R-1.2,\s*\R+0.3) {circle of latitude $s$\\ (radius $\sqrt{1-s^{2}}$)};
\node[orange!80!black,font=\small,align=left] at (-\R-1.6,-0.05) {band $|s|<\varepsilon/|\eta|$\\ $\Leftrightarrow\ |\eta\cdot\xi|<\varepsilon$};
\coordinate (Pb) at ({\R*sin(\thb)*cos(\ph+\dph/2)},{\R*cos(\thb)+\t*\R*sin(\thb)*sin(\ph+\dph/2)});
\node[font=\scriptsize,anchor=north,fill=white,fill opacity=0.85,text opacity=1,inner sep=1pt] at ($(Pb)+(-0.05,-0.04)$) {$\sin\theta\,\mathrm{d}\sigma_{d-2}(\omega)$};
\node[font=\small,align=center] at (0,-\R-1.55) {shaded patch:\quad $\mathrm{d}\sigma(\xi)=\underbrace{\sin^{d-2}\theta\,\mathrm{d}\sigma_{d-2}(\omega)}_{\text{piece of latitude sphere}}\;\cdot\underbrace{\mathrm{d}\theta}_{\text{thickness}}$};
\node[font=\small] at (0,-\R-0.75) {$s=\xi\cdot\hat\eta=\cos\theta,\qquad \mathrm{d}\sigma(\xi)=(1-s^{2})^{\frac{d-3}{2}}\,\mathrm{d}s\,\mathrm{d}\sigma_{d-2}(\omega)$};
\end{tikzpicture}
\caption{Schematic illustration of the slice appearing in \textbf{Step~2} of the proof of \Cref{lem:flag-identity}. The figure was generated with the assistance of Claude Opus~5.5.} \label{fig:slice}
\end{figure}

\noindent\textbf{Step~2 (Integrating first in $\xi$).}
Fix $\eta\neq0$ and write $\hat{\eta}:=\eta/\abs{\eta}$. Every $\xi\in\mS^{d-1}\setminus\{\pm\hat{\eta}\}$ can be written uniquely as 
\begin{equation*}
\xi=s\hat{\eta}+\sqrt{1-s^{2}}\omega \quad \text{with $s\in(-1,1)$ and $\omega\in\mS_{\eta}$.} 
\end{equation*}
In these coordinates, we have the standard slice formula 
\begin{equation*}
\rmd\sigma(\xi) = (1-s^{2})^{\frac{d-3}{2}}\,\rmd s\,\rmd\sigma_{d-2}(\omega). 
\end{equation*}
For $d=2$, $\mS_{\eta}$ consists of two points and $\sigma_{0}$ is the counting measure. 
Since $\eta\cdot\xi=\abs{\eta}s$, we obtain 
\begin{equation*}
\begin{aligned}
I_{\varepsilon}(\eta) &:= \frac{1}{2\varepsilon}\int_{\mS^{d-1}}G(\eta,\xi)\chi_{\{\abs{\eta\cdot\xi}<\varepsilon\}}\,\rmd\sigma(\xi) \\ 
&= \frac{1}{2\varepsilon}\int_{\abs{s}<\varepsilon/\abs{\eta}}(1-s^{2})^{\frac{d-3}{2}} \left( \int_{\mS_{\eta}} G(\eta,s\hat{\eta}+\sqrt{1-s^{2}}\omega)\,\rmd\sigma_{d-2}(\omega)\right)\,\rmd s  
\end{aligned}
\end{equation*}
A schematic illustration of the above discussion is provided in \Cref{fig:slice}. By continuity of $G$, we have 
\begin{equation*}
I_{\varepsilon}(\eta) \rightarrow \frac{1}{\abs{\eta}}\int_{\mS_{\eta}} G(\eta,\omega)\,\rmd\sigma_{d-2}(\omega) = \frac{1}{\abs{\eta}}\int_{\mS_{\eta}} F(\eta,\omega)\,\rmd\sigma_{d-2}(\omega) \quad \text{as $\varepsilon\searrow0$.} 
\end{equation*}
To pass the limit under $\int\,\rmd\eta$, we split $\mR^{d}$ as follows: 
\begin{itemize}
\item If $\abs{\eta}\ge2\varepsilon$, then $\abs{s}<\frac{1}{2}$ on the domain of integration, so $(1-s^{2})^{\frac{d-3}{2}}\le2$ (also when $d=2$). Hence 
\begin{equation*}
I_{\varepsilon}(\eta) \le 2\abs{\mS^{d-2}}\norm{G}_{L^{\infty}(\mR^{d}\times\mS^{d-1})}\abs{\eta}^{-1}\chi_{B_{R}}(\eta). 
\end{equation*} 
This function is integrable on $\mR^{d}$ because $d\ge2$. 
\item If $\abs{\eta}<2\varepsilon$, then 
\begin{equation*}
I_{\varepsilon}(\eta) \le \frac{1}{2\varepsilon}\abs{\mS^{d-1}}\norm{G}_{L^{\infty}(\mR^{d}\times\mS^{d-1})}. 
\end{equation*}
Hence 
\begin{equation*}
\int_{B_{2\varepsilon}}I_{\varepsilon}\,\rmd\eta \le C\varepsilon^{d-1} \rightarrow0. 
\end{equation*}
\end{itemize}
By dominated convergence theorem, 
\begin{equation}
J_{\varepsilon} = \int_{\mR^{d}} I_{\varepsilon}(\eta)\,\rmd\eta \rightarrow \int_{\mR^{d}}\frac{1}{\abs{\eta}}\int_{\mS_{\eta}}F(\eta,\xi)\,\rmd\sigma_{d-2}^{\eta}(\xi)\,\rmd\eta \quad \text{as $\varepsilon\searrow0$.} \label{eq:integrating-first-eta} 
\end{equation}

\medskip 

\noindent \textbf{Conclusion.} Comparing the limits \eqref{eq:integrating-first-xi} and \eqref{eq:integrating-first-eta} proves the identity for $F\in C_{c}(T\mS^{d-1})$. 
\end{proof}

\begin{remark*}
In particular, if $F=F(\eta)$ is independent of $\xi$-variable, then 
\begin{equation*}
\int_{\mS^{d-1}}\int_{\xi^{\perp}}F(\eta)\,\rmd\eta\,\rmd\sigma(\xi) = \abs{\mS^{d-2}}\int_{\mR^{d}}\frac{1}{\abs{\eta}}F(\eta)\,\rmd\eta, 
\end{equation*} 
which is precisely the identity in \cite[Chapter~VII, (2.8)]{Natterer2001}. 
\end{remark*}

\section*{Acknowledgments}
PZK is supported by the National Science and Technology Council of Taiwan (NSTC 115-2628-M-004-001), and by the National Center for Theoretical Sciences of Taiwan. 
SKS is supported by IIT Bombay seed grant (RD/0524-IRCCSH0-021) and ANRF Early Career Research Grant (ECRG) (RD/0125-ANRF000-016).

\section*{AI declaration}

LLM tools were used to assist in creating the figures, improving language style, and proofreading.  The authors take full responsibility for the content of the manuscript.

\bibliographystyle{custom}
\bibliography{ref}

\end{sloppypar}
\end{document}